\documentclass[final,onefignum,onetabnum,onealgnum]{siamart251216}

\usepackage{amsmath,amsfonts,amsopn,amssymb}
\usepackage{accents}
\usepackage[shortlabels]{enumitem}
\usepackage{algorithm,algorithmic}
\numberwithin{theorem}{section}
\newsiamremark{assumption}{Assumption}
\newsiamremark{remark}{Remark}
\newsiamremark{example}{Example}
\crefname{assumption}{Assumption}{Assumptions}
\crefname{remark}{Remark}{Remarks}
\crefname{example}{Example}{Examples}
\crefname{appendix}{Appendix}{Appendices}

\headers{Subspace correction for composite quadratic optimization}{Jongho Park}
\title{A sharp convergence estimate\\ for successive subspace correction methods\\ for composite quadratic optimization\thanks{This work was supported by the University Development Fund from The Chinese University of Hong Kong, Shenzhen (UDF01004630).}}
\author{Jongho Park\thanks{School of Science and Engineering, The Chinese University of Hong Kong, Shenzhen, Guangdong 518172, China
 (\email{jonghopark@cuhk.edu.cn}).}}
\hypersetup{pdftitle={A sharp convergence estimate for successive subspace correction methods for composite quadratic optimization},pdfauthor={Jongho Park}}

\begin{document}
\maketitle

\begin{abstract}
We derive a variational identity for the sharp energy contraction factor of successive subspace correction methods for composite quadratic optimization on Hilbert spaces.
The identity extends the Xu--Zikatanov identity to problems with a possibly nonsmooth convex term, allowing for a positive semidefinite quadratic part and inexact local problems that may depend on the preceding corrections.
In the absence of uniform contraction, we give sufficient conditions for convergence in energy and for a sublinear rate.
We apply our theory to the block Gauss--Seidel method, the Dykstra algorithm, and multigrid methods for variational inequalities to obtain new convergence results.
For the block Gauss--Seidel method, we relate uniform contraction to quadratic growth and compare its contraction factor with that of the corresponding linear method.
For the Dykstra algorithm, we derive the sharp contraction factor of the dual energy without assuming dual attainment and characterize uniform contraction.
For multigrid methods for variational inequalities, we provide sharp mesh-dependent bounds on the contraction factors.
\end{abstract}

\begin{keywords}
subspace correction method, composite quadratic optimization, Xu--Zikatanov identity, block Gauss--Seidel method, Dykstra algorithm, monotone multigrid
\end{keywords}
\begin{AMS}
65K10, 
65K15, 
65N55, 
90C25 
\end{AMS}

\section{Introduction}
\label{Sec:Introduction}
In this paper, we derive a variational identity for the sharp energy contraction factor of successive subspace correction methods~\cite{Xu:1992} for composite quadratic optimization~\cite{Nesterov:2013}.
We consider the minimization of the energy
\begin{equation*}
E(v)=\frac12\langle Av,v\rangle-\langle f,v\rangle+G(v),\quad v\in V,
\end{equation*}
where $V$ is a Hilbert space, $A\colon V\to V^*$ is a bounded symmetric positive semidefinite linear operator, $f\in V^*$, and $G\colon V\to\overline{\mathbb R}$ is proper, lower semicontinuous, and convex.
For $G=0$, we recover the linear problem $Au=f$.
If $G$ is the indicator of a closed convex set, we obtain a variational inequality~\cite{BK:2012,Tai:2003}.

Subspace correction methods provide a unified framework for block relaxation, domain decomposition, and multigrid methods~\cite{Xu:1992}.
Given a decomposition of $V$ into a sum of subspaces, the successive subspace correction method solves a local problem on each subspace in turn, updating the iterate after each correction.
For linear problems, the Xu--Zikatanov identity~\cite{XZ:2002} expresses the energy norm of the error propagation operator in terms of the space decomposition, the ordering of the subspaces, and the local operators.
The square of this norm is precisely the sharp energy contraction factor.
An alternative proof of the identity based on the auxiliary space method was given in~\cite{Chen:2011}, and extensions to semidefinite problems can be found in~\cite{LWXZ:2008,PX:2025,WLXZ:2008}.

Although subspace correction methods were originally developed for linear problems~\cite{Xu:1992}, they extend naturally to convex optimization problems, as shown in the early works~\cite{Carstensen:1997,TE:1998,TX:2002}.
They have also been applied to variational inequalities~\cite{Badea:2006,BK:2012,BTW:2003,Tai:2003}.
For parallel subspace correction methods, an exact variational characterization of the correction generalizing that for linear problems~\cite{Brenner:2013,PX:2025,XZ:2002} was obtained in~\cite{LP:2025,Park:2020}.
For successive methods, however, a sharp variational characterization of the energy contraction factor has remained open in this generality, although efficient algorithms and convergence estimates have been developed (see, e.g.,~\cite{CHW:2020,HL:2025}).
While all local problems in the parallel method are defined at the same iterate, the successive method updates the iterate after each correction.
The nonlinear effects thus accumulate during a sweep, making the analysis substantially more involved.
In this paper, we resolve this problem and investigate how the addition of $G$ affects the convergence rate, including its relation to that of the corresponding linear problem.

Let $u$ be a minimizer of $E$ and let $u^+$ be obtained from $u^0$ by one sweep of the successive subspace correction method.
Our main result, \cref{Thm:SSC}, gives the identity
\begin{equation*}
\sup_{\substack{f\in\operatorname{ran}(A+\partial G),\\u^0\in\operatorname{dom}G}}
\frac{E(u^+)-E(u)}{E(u^0)-E(u)}=\frac{c_G}{1+c_G},
\end{equation*}
where $c_G$ is given by a variational problem involving the local corrections and subgradients.
The supremum is taken over all initial iterates and all choices of $f$ for which a minimizer exists.
The range of $A$ need not be closed, and we allow for overlapping subspaces, nonsymmetric local operators, and inexact local problems that may depend on the preceding corrections.
In the linear case, including semidefinite problems~\cite{LWXZ:2008,PX:2025}, we recover the Xu--Zikatanov identity~\cite{XZ:2002}.
We also derive upper bounds for the contraction factor using stable decompositions and a strengthened Cauchy--Schwarz inequality (cf.~\cite{BPWX:1991,TW:2005}), together with lower bounds for constrained problems.
Even in the absence of uniform contraction, we give sufficient conditions for convergence in energy and for a sublinear rate.

Our abstract results have a broad range of applications and yield new convergence results for several classical algorithms.
We first consider the block Gauss--Seidel method, also known as block coordinate descent~\cite{Beck:2015,CP:2015,Tseng:2001}.
For block separable $G$, the sharp linear contraction factor remains an upper bound if $\ker E=\ker A$, in particular if $A$ is injective.
This comparison can fail for overlapping subspaces.
We also characterize uniform contraction in terms of quadratic growth and strong convexity modulo the kernel.

Our second application is the Dykstra algorithm~\cite{Dykstra:1983} for projecting onto the intersection of closed convex sets.
This algorithm is equivalent to the block Gauss--Seidel method applied to a dual problem~\cite{GM:1989,Han:1988,JPX:2025,Tibshirani:2017}.
We derive the sharp contraction factor of the dual energy without assuming dual attainment, characterize uniform contraction, and obtain convergence estimates for the primal iterates.

Our final application concerns multigrid methods for variational inequalities.
We derive sharp mesh-dependent bounds for methods with exact local problems~\cite{Badea:2006,BTW:2003,Park:2024VI}, monotone multigrid~\cite{Kornhuber:1994,Kornhuber:1996,Mandel:1984}, and a constraint decomposition method~\cite{BF:2024,Tai:2003}.
By establishing the sharp dependence of the contraction factors on the mesh size, we answer, in particular, the question raised in~\cite{Badea:2014} regarding the sharpness of convergence estimates for multigrid methods in three dimensions.
For semilinear elliptic problems, we also show that the upper bound for exact local problems is independent of the nonlinearity, extending the observation made in~\cite{Park:2024} for parallel subspace correction methods to successive methods.

The rest of this paper is organized as follows.
In \cref{Sec:Methods}, we introduce the model problem and the subspace correction methods.
In \cref{Sec:SSC}, we derive the generalized Xu--Zikatanov identity and bounds for the contraction factor.
In \cref{Sec:Semidefinite}, we analyze convergence without a uniform contraction factor.
In \cref{Sec:Block}, we apply our theory to the block Gauss--Seidel method.
In \cref{Sec:Dykstra}, we derive convergence estimates for the Dykstra algorithm.
In \cref{Sec:Obstacle}, we analyze multigrid methods for variational inequalities.
We conclude in \cref{Sec:Conclusion}.

\subsection{Notation}
\label{Sec:Notation}
Here, we present some notation used throughout this paper.
All Hilbert spaces are real.
For a Hilbert space $V$, we denote its inner product and norm by $(\cdot,\cdot)$ and $\|\cdot\|$, respectively, and the duality pairing between its topological dual space $V^*$ and $V$ by $\langle\cdot,\cdot\rangle$.
We identify $V^{**}$ with $V$.
For a subspace $U$ of $V$, we denote its orthogonal complement in $V$ and its annihilator in $V^*$ by $U^\perp$ and $U^\circ$, respectively.
We equip product spaces with their usual inner products and write $\undertilde v=\{v_j\}_{j=1}^J$ for an element of $\prod_{j=1}^J V_j$.

We denote the transpose of a bounded linear operator $T$ by $T^t$.
For bounded symmetric positive semidefinite linear operators $T\colon V\to V^*$ and $R\colon V^*\to V$, we use the seminorms
\begin{equation*}
\|v\|_T^2=\langle Tv,v\rangle,\quad v\in V,\quad
\|\eta\|_R^2=\langle\eta,R\eta\rangle,\quad \eta\in V^*.
\end{equation*}
If a linear operator $S\colon V\to V$ leaves $\ker T$ invariant, its induced norm on $V/\ker T$ is given by $\|S\|_T=\sup_{\|v\|_T=1}\|Sv\|_T$, possibly $\infty$.

For a subset $K$ of $V$, we write $\operatorname{dist}(v,K)=\inf_{w\in K}\|v-w\|$.
The indicator functional $\chi_K$ is zero on $K$ and $\infty$ elsewhere.
If $K$ is nonempty, closed, and convex, we denote the projection of $v$ onto $K$ by $\operatorname{proj}_K v$.

Let $G\colon V\to\overline{\mathbb R}$ be a proper convex functional, where $\overline{\mathbb R}$ denotes the extended real line.
For $w\in\operatorname{dom} G=\{v\in V:G(v)<\infty\}$, the subdifferential of $G$ at $w$ is given by
\begin{equation}
\label{subgradient}
\partial G(w)=\{\eta\in V^*:G(v)\geq G(w)+\langle \eta,v-w\rangle\text{ for all }v\in V\}.
\end{equation}
We set $\partial G(w)=\emptyset$ for $w\notin\operatorname{dom} G$ and write $\operatorname{dom}\partial G=\{w\in V:\partial G(w)\ne\emptyset\}$.
For $\eta\in\partial G(w)$, the Bregman distance associated with $G$ is given by
\begin{equation}
\label{Bregman_G}
D_G(v,w;\eta)=G(v)-G(w)-\langle \eta,v-w\rangle\geq0,\quad v\in V.
\end{equation}
The convex conjugate of $G$ is defined by $G^*(\eta)=\sup_{v\in V}\{\langle\eta,v\rangle-G(v)\}$, $\eta\in V^*$.

As in~\cite{LP:2025}, we define the kernel of a proper, lower semicontinuous, and convex functional $E$ by
\begin{equation}
\label{null_directions}
\ker E=\{\phi\in V:E(v+\phi)=E(v)\text{ for all }v\in V\}.
\end{equation}
By the definition of $E^*$ and biconjugacy, we have
\begin{equation}
\label{kernel_dual}
\ker E=\{\phi\in V:\langle h,\phi\rangle=0\text{ for all }h\in\operatorname{dom}E^*\}.
\end{equation}
In particular, $\ker E$ is a closed subspace of $V$.

We write $a\lesssim b$ or $b\gtrsim a$ if $a\leq Cb$ for some $C>0$ independent of the parameters under consideration, and $a\simeq b$ if $a\lesssim b$ and $b\lesssim a$.
We set $\inf\emptyset=\infty$, so that $\operatorname{dist}(v,\emptyset)=\infty$, and take the supremum of an empty set of nonnegative quantities to be zero.
In infima and suprema of quotients, we set $\frac00=0$ and $\frac a0=\pm\infty$ for $\pm a>0$.
We interpret $\frac{c}{1+c}$ as one if $c=\infty$.

\section{Subspace correction methods for composite quadratic problems}
\label{Sec:Methods}
In this section, we review subspace correction methods~\cite{Xu:1992,XZ:2002} for solving composite quadratic problems~\cite{BK:2012,Park:2020}.
We first introduce a model problem on a Hilbert space and describe the space decomposition and the associated local problems.
Our assumptions on the local problems extend those for linear problems~\cite{XZ:2002,XZ:2017} and relax the local stability condition on the nonsmooth term in~\cite{Park:2020}.
We then present the successive and parallel subspace correction methods.
For the parallel method, we recall the variational characterization in~\cite{LP:2025,Park:2020}, which reduces to the sharp identity for linear problems~\cite{Brenner:2013,XZ:2002}.

\subsection{Model problem}
\label{Sec:Model}
As a model problem, we consider the following composite quadratic optimization problem on a Hilbert space $V$~\cite{Nesterov:2013}:
\begin{equation}
\label{model}
\min_{v\in V}\{E(v):=F(v)+G(v)\},
\quad F(v)=\frac12\langle Av,v\rangle-\langle f,v\rangle,
\end{equation}
where $A\colon V\to V^*$ is a bounded symmetric positive semidefinite linear operator, $f\in V^*$, and $G\colon V\to\overline{\mathbb R}$ is proper, lower semicontinuous, and convex.
We assume that $f\in\operatorname{ran}(A+\partial G)$, i.e.,~\eqref{model} admits a minimizer $u$.
If $A$ is coercive, then $E$ is strongly convex and hence has a unique minimizer for every $f\in V^*$~\cite[Corollary~11.16]{BC:2011}.

The optimality condition for~\eqref{model} reads
\begin{equation}
\label{optimality}
f-Au\in\partial G(u).
\end{equation}
By~\eqref{Bregman_G} and~\eqref{optimality}, we have
\begin{equation}
\label{growth}
E(v)-E(u)=\frac12\|v-u\|_A^2+D_G(v,u;f-Au)
\geq\frac12\|v-u\|_A^2,
\quad v\in\operatorname{dom} G.
\end{equation}
Together with~\eqref{null_directions},~\eqref{growth} yields
\begin{equation}
\label{minimizers}
u+\ker E\subset\operatorname*{arg\,min} E\subset u+\ker A.
\end{equation}
In particular, $\|v-u\|_A$ is independent of the choice of the minimizer $u$.

It follows from~\eqref{null_directions} and~\eqref{minimizers} that
\begin{equation}
\label{affine_shift}
\ker E\subset\ker A,\quad G(v+\phi)=G(v)+\langle f,\phi\rangle,\quad v\in V,\quad \phi\in\ker E.
\end{equation}
If $G=0$, then $\ker E=\ker A$ by~\eqref{growth}.
As $f$ varies in $\operatorname{ran}(A+\partial G)$, the sets $\operatorname{dom}E^*$ are translates of one another and all contain zero.
Hence they have the same linear span, so that $\ker E$ is independent of $f$ by~\eqref{kernel_dual}.

\subsection{Space decomposition}
\label{Sec:SpaceDecomposition}
We assume that $V$ admits the space decomposition
\begin{equation}
\label{space_decomposition}
V=\sum_{j=1}^J\Pi_jV_j,
\end{equation}
where $J$ is a positive integer, $V_j$ is a Hilbert space, and $\Pi_j\colon V_j\to V$ is a bounded linear operator.
For $1\leq j\leq J$, we set $A_j=\Pi_j^t A\Pi_j$ and take a bounded linear operator $R_j\colon V_j^*\to V_j$ as an approximate inverse of $A_j$.
If $A$ is coercive, then $A_j$ is coercive if and only if $\Pi_j$ is bounded below.
We summarize the notation for the local problems in \cref{Tab:local}.

At the current iterate $v\in\operatorname{dom}G$, we choose a local functional $G_j\colon V_j\to\overline{\mathbb R}$.
We impose the following conditions on $R_j$ and $G_j$.

\begin{assumption}[local problems]
\label[assumption]{Ass:local}
For $1\leq j\leq J$ and each current iterate $v\in\operatorname{dom}G$, the following hold.
\begin{enumerate}[(a)]
\item $\bar R_j:=R_j+R_j^t-R_j^tA_jR_j$ is coercive on $V_j^*$.
\item $G_j$ is proper, lower semicontinuous, and convex, and $G_j(0)=0$.
\item For $z\in\operatorname{dom}\partial G_j$ and $\eta_j\in\partial G_j(z)$, we have
\begin{equation*}
G(v+\Pi_jz)-G(v)\leq\langle \eta_j,z\rangle.
\end{equation*}
\end{enumerate}
\end{assumption}

We define the local correction $w_j\in V_j$ by
\begin{equation}
\label{local_problem}
0\in\Pi_j^t(Av-f)+R_j^{-1}w_j+\partial G_j(w_j).
\end{equation}
By \cref{Ass:local}(a) and (b), $R_j$ has a coercive inverse and~\eqref{local_problem} is uniquely solvable.
Moreover,~\eqref{local_problem} and \cref{Ass:local} yield
\begin{equation}
\label{local_decrease}
E(v+\Pi_jw_j)\leq E(v).
\end{equation}

If $R_j$ is symmetric, then~\eqref{local_problem} is equivalent to
\begin{equation}
\label{local_minimization}
w_j=\operatorname*{arg\,min}_{z\in V_j}
\left\{\langle F'(v),\Pi_jz\rangle+\frac12\|z\|_{R_j^{-1}}^2+G_j(z)\right\}.
\end{equation}
We call $G_j$ exact if $G_j(z)=G(v+\Pi_jz)-G(v)$ for all $z\in V_j$.
If $A_j$ is coercive, $R_j=A_j^{-1}$, and $G_j$ is exact, then~\eqref{local_minimization} reduces to
\begin{equation*}
w_j=\operatorname*{arg\,min}_{z\in V_j}E(v+\Pi_jz).
\end{equation*}

\begin{table}
\caption{Notation for the local problems, $1\leq j\leq J$.}
\label{Tab:local}
\centering
\begin{tabular}{ll}
\hline
Symbol & Description\\
\hline
$V_j$ & Local space\\
$\Pi_j\colon V_j\to V$ & Transfer operator\\
$A_j=\Pi_j^t A\Pi_j\colon V_j\to V_j^*$ & Local operator\\
$R_j\colon V_j^*\to V_j$ & Approximate inverse of $A_j$\\
$\bar R_j=R_j+R_j^t-R_j^tA_jR_j$ & Symmetrized local operator\\
$G_j\colon V_j\to\overline{\mathbb R}$ & Local convex functional\\
$w_j\in V_j$ & Local correction\\
\hline
\end{tabular}
\end{table}

\begin{remark}
\label[remark]{Rem:local_operators}
As discussed in, e.g.,~\cite[Lemma~4.1]{XZ:2002} and~\cite[Theorem~4.1]{XZ:2017}, if $A_j$ is coercive, then \cref{Ass:local}(a) is equivalent to $\|I-R_jA_j\|_{A_j}<1$.
More generally, \cref{Ass:local}(a) is equivalent to $R_j$ being an isomorphism and $R_j^{-1}+R_j^{-t}-A_j$ being coercive.
\end{remark}

\begin{remark}
\label[remark]{Rem:semidefinite_local}
For semidefinite problems, conditions weaker than coercivity of $\bar R_j$ have been considered in~\cite{PX:2025,WLXZ:2008}.
For simplicity, we require coercivity as in \cref{Ass:local}(a).
\end{remark}

\begin{remark}
\label[remark]{Rem:local_stability}
With $G_j(0)=0$, the local stability condition on $G$ in~\cite[Assumption~4.3]{Park:2020} reads
\begin{equation}
\label{local_majorization}
G(v+\Pi_jz)-G(v)\leq G_j(z),\quad z\in V_j.
\end{equation}
By the subgradient inequality~\eqref{subgradient} and \cref{Ass:local}(b), $G_j(z)\leq\langle \eta_j,z\rangle$ for $\eta_j\in\partial G_j(z)$.
Hence \cref{Ass:local}(c) is weaker than~\eqref{local_majorization}.
\end{remark}

\subsection{Successive subspace correction method}
\label{Sec:Successive}
In the successive subspace correction method, we solve the local problems~\eqref{local_problem} sequentially, updating the iterate after each correction as in \cref{Alg:SSC}.

\begin{algorithm}
\caption{Successive subspace correction method for~\eqref{model}}
\label{Alg:SSC}
\begin{algorithmic}
\STATE Given $\displaystyle u^0\in\operatorname{dom} G$.
\FOR{$j=1,\dots,J$}
\STATE Compute $\displaystyle w_j$ by~\eqref{local_problem} with $\displaystyle v=u^{j-1}$.
\STATE Set $\displaystyle u^j=u^{j-1}+\Pi_jw_j$.
\ENDFOR
\STATE Set $\displaystyle u^+=u^J$.
\end{algorithmic}
\end{algorithm}

At the $j$th step of \cref{Alg:SSC}, $G_j$ may depend on the initial iterate $u^0$, a prescribed decomposition of $u^0$, and the preceding corrections $w_1,\dots,w_{j-1}$.
Thus the current iterate $u^{j-1}$ alone need not determine $G_j$.

By~\eqref{local_decrease}, we have $E(u^j)\leq E(u^{j-1})$ for $1\leq j\leq J$.
For each local correction $w_j$, we write
\begin{equation}
\label{sweep_subgradient}
\xi_j=\Pi_j^t(f-Au^{j-1})-R_j^{-1}w_j
\in\partial G_j(w_j).
\end{equation}
Starting from $u^{(0)}\in\operatorname{dom}G$, we apply \cref{Alg:SSC} repeatedly.
At sweep $n\geq0$, we take $u^0=u^{(n)}$ and set $u^{(n+1)}=u^+$.

\subsection{Parallel subspace correction method}
\label{Sec:PSC}
In the parallel subspace correction method, we solve the local problems~\eqref{local_problem} in parallel at the same iterate $v=u^0\in\operatorname{dom}G$.
We then set
\begin{equation}
\label{PSC_iteration}
u^+=u^0+\tau\sum_{j=1}^J\Pi_jw_j,
\end{equation}
where $\tau>0$ is a relaxation parameter.
By~\eqref{local_decrease} and the convexity of $E$, we have
\begin{equation*}
E(u^+)\leq (1-J\tau)E(u^0)+\tau\sum_{j=1}^J E(u^0+\Pi_jw_j)\leq E(u^0)
\end{equation*}
for any $0<\tau\leq 1/J$.
In applications, the strengthened convexity condition in~\cite[Assumption~4.2]{Park:2020} may allow larger values of $\tau$.

When each $R_j$ is symmetric, the parallel correction admits the following variational characterization (see~\cite[Lemma~4.2]{LP:2025} and~\cite[Lemma~4.5]{Park:2020}).

\begin{proposition}
\label{Prop:PSC}
Suppose that the local problems satisfy \cref{Ass:local} and each $R_j$ is symmetric.
For $u^0\in\operatorname{dom} G$, let $w_j$ be given by~\eqref{local_minimization} with $v=u^0$.
Then
\begin{equation}
\label{PSC_characterization}
\sum_{j=1}^J\Pi_jw_j=\operatorname*{arg\,min}_{v\in V}
\biggl\{\langle F'(u^0),v\rangle+
\inf_{\substack{v_j\in V_j,\\\sum_j\Pi_jv_j=v}}
\sum_{j=1}^J\left(\frac12\|v_j\|_{R_j^{-1}}^2+G_j(v_j)\right)\biggr\}.
\end{equation}
\end{proposition}

\begin{remark}
\label[remark]{Rem:PSC_linear}
Under the assumptions of \cref{Prop:PSC}, if $G=G_j=0$, the infimum in~\eqref{PSC_characterization} is given by
\begin{equation*}
\inf_{\substack{v_j\in V_j,\\\sum_j\Pi_jv_j=v}}
\frac12\sum_{j=1}^J\|v_j\|_{R_j^{-1}}^2
=\frac12\|v\|_{B^{-1}}^2,\quad B=\sum_{j=1}^J\Pi_jR_j\Pi_j^t
\end{equation*}
(see~\cite{Brenner:2013} and~\cite[Lemma~2.4]{XZ:2002}).
In particular,~\eqref{PSC_iteration} reduces to the preconditioned Richardson method
\begin{equation*}
u^+=u^0+\tau B(f-Au^0).
\end{equation*}
\end{remark}

\section{The sharp energy contraction factor}
\label{Sec:SSC}
In this section, we derive the sharp energy contraction factor of the successive subspace correction method presented in \cref{Alg:SSC}.
We express this factor in terms of the local corrections and subgradients, thereby extending the Xu--Zikatanov identity~\cite{XZ:2002} to the composite quadratic problem~\eqref{model}.
We then derive an upper bound for the constant in the identity using a stable decomposition and a strengthened Cauchy--Schwarz inequality~(cf.~\cite{BPWX:1991,TW:2005}).
For constrained problems, we also derive lower bounds.

\subsection{A generalized Xu--Zikatanov identity}
\label{Sec:sharp_contraction}
We consider \cref{Alg:SSC} for arbitrary $u^0\in\operatorname{dom}G$ and $f\in\operatorname{ran}(A+\partial G)$.
The operators $R_j$ and the rule for choosing $G_j$ are independent of $f$.

Given $v^0\in\operatorname{dom}G$ and $\undertilde w\in\prod_{j=1}^JV_j$, we set
\begin{equation*}
v^j=v^{j-1}+\Pi_jw_j,\quad 1\leq j\leq J.
\end{equation*}
As in \cref{Alg:SSC}, the choice of $G_j$ may depend on $v^0$, a prescribed decomposition of $v^0$, and the preceding corrections $w_1,\dots,w_{j-1}$.
We define the set of paths $\mathcal S\subset V\times\prod_{j=1}^J V_j$ by
\begin{equation}
\label{SSC_path}
\mathcal S= \{(v^0,\undertilde w):v^0\in\operatorname{dom}G,\ w_j\in\operatorname{dom}\partial G_j,\ 1\leq j\leq J \}.
\end{equation}
For $(v^0,\undertilde w)\in\mathcal S$, we have $v^j\in\operatorname{dom}G$ by \cref{Ass:local}(c).
We also define a subset $\widetilde{\mathcal S}$ of $V\times\prod_{j=1}^J V_j\times\prod_{j=1}^J V_j^*$ by
\begin{equation}
\label{SSC_subgradients}
\widetilde{\mathcal S}= \{(v^0,\undertilde w,\undertilde\eta):(v^0,\undertilde w)\in\mathcal S,\ \eta_j\in\partial G_j(w_j),\ 1\leq j\leq J \}.
\end{equation}
For the corrections $w_j$ in \cref{Alg:SSC} and the subgradients $\xi_j$ in~\eqref{sweep_subgradient}, we have $(u^0,\undertilde w,\undertilde\xi)\in\widetilde{\mathcal S}$.

For $(v^0,\undertilde w,\undertilde\eta)\in\widetilde{\mathcal S}$ and $\undertilde v\in\prod_{j=1}^JV_j$, we set
\begin{equation}
\label{G_difference}
\mathcal G(\undertilde v;v^J,\undertilde\eta)
=G\left(v^J-\sum_{j=1}^J\Pi_jv_j\right)-G(v^J)
+\sum_{j=1}^J\langle\eta_j,v_j\rangle.
\end{equation}
Here $\mathcal G$ plays the role of a Bregman distance between $v^J-\sum_{j=1}^J\Pi_jv_j$ and $v^J$.
Indeed, if $\eta_j=\Pi_j^t\eta$ for some $\eta\in\partial G(v^J)$ and all $j$, then by~\eqref{Bregman_G} and~\eqref{G_difference},
\begin{equation*}
\mathcal G(\undertilde v;v^J,\undertilde\eta)=D_G\left(v^J-\sum_{j=1}^J\Pi_jv_j,v^J;\eta\right).
\end{equation*}
In general, $\mathcal G$ may depend on the decomposition of $\sum_j\Pi_jv_j$ and may take negative values.
For $\undertilde v=\undertilde w$, however, \cref{Ass:local}(c) gives
\begin{equation}
\label{G_drop}
\mathcal G(\undertilde w;v^J,\undertilde\eta)
=G(v^0)-G(v^J)+\sum_{j=1}^J\langle\eta_j,w_j\rangle\geq0.
\end{equation}

The following theorem, the main result of this paper, gives the sharp energy contraction factor of \cref{Alg:SSC} over all initial iterates $u^0$ and right-hand sides $f$.

\begin{theorem}
\label{Thm:SSC}
Suppose that the local problems satisfy \cref{Ass:local}.
Let $u^+$ be obtained from $u^0$ by \cref{Alg:SSC}.
Then
\begin{equation}
\label{SSC_worst}
\sup_{\substack{f\in\operatorname{ran}(A+\partial G),\\u^0\in\operatorname{dom} G}}\frac{E(u^+)-E(u)}{E(u^0)-E(u)}=\frac{c_G}{1+c_G},
\end{equation}
where
\begin{equation}
\label{SSC_primal}
c_G=\sup_{\substack{(v^0,\undertilde w,\undertilde\eta)\in\widetilde{\mathcal S},\\v\in\operatorname{dom}G}}
\inf_{\substack{v_j\in V_j,\\\sum_j\Pi_jv_j\in v^J-v+\ker E}}
\frac{\displaystyle\sum_{j=1}^J\langle R_j^{-1}w_j,z_j\rangle-\frac12\|v^J-v\|_A^2-\mathcal G(\undertilde v;v^J,\undertilde\eta)}
{\displaystyle\frac12\sum_{j=1}^J\|R_j^{-1}w_j\|_{\bar R_j}^2+\mathcal G(\undertilde w;v^J,\undertilde\eta)},
\end{equation}
with $\widetilde{\mathcal S}$ and $\mathcal G$ defined in~\eqref{SSC_subgradients} and~\eqref{G_difference}, respectively, and
\begin{equation}
\label{XZ_z}
z_j=R_j^t\Pi_j^t A\sum_{i=1}^j\Pi_iv_i-v_j,\quad 1\leq j\leq J.
\end{equation}
\end{theorem}

For the proof of \cref{Thm:SSC}, we first consider a fixed $f$.
For $M\in(0,\infty]$, we set
\begin{equation}
\label{SSC_sublevel}
c_{G,f}(M)=\sup_{\substack{u^0\in\operatorname{dom}G,\\0<E(u^0)-E(u)\leq M}}
\frac{E(u^+)-E(u)}{E(u^0)-E(u^+)}.
\end{equation}
The constant $c_{G,f}(M)$ is nondecreasing in $M$.
Since $E(u^0)-E(u)=(E(u^0)-E(u^+))+(E(u^+)-E(u))$, the supremum in~\eqref{SSC_worst}, restricted to the given $f$ and $0<E(u^0)-E(u)\leq M$, equals $\frac{c_{G,f}(M)}{1+c_{G,f}(M)}$.
Thus it suffices to show that $c_G$ defined in~\eqref{SSC_primal} satisfies
\begin{equation}
\label{SSC_constant_relation}
c_G=\sup_{f\in\operatorname{ran}(A+\partial G)}c_{G,f}(\infty).
\end{equation}
The following lemma shows that if the energy contraction factor in \cref{Thm:SSC} is less than one, then $E$ induces a strongly convex functional on $V/\ker E$.
In particular, $E$ is semicoercive in the sense of~\cite{LP:2025}.

\begin{lemma}
\label{Lem:SSC_growth}
Suppose that the local problems satisfy \cref{Ass:local}.
\begin{enumerate}[(a)]
\item If $c_{G,f}(M)<\infty$ for some $M\in(0,\infty]$, there exists $C>0$ such that
\begin{equation}
\label{sublevel_growth}
\operatorname{dist}(v,\operatorname*{arg\,min} E)^2\leq C(E(v)-E(u))
\end{equation}
for any $v\in\operatorname{dom} G$ such that $E(v)-E(u)\leq M$.
\item If $c_{G,f}(\infty)$ is bounded uniformly in $f$, there exists $\mu>0$ such that
\begin{equation}
\label{strong_modulo}
v\longmapsto E(v)-\frac{\mu}{2}\operatorname{dist}(v,\ker E)^2\quad\text{is convex}.
\end{equation}
Moreover,~\eqref{strong_modulo} implies
\begin{equation}
\label{SSC_load_range}
\operatorname{ran}\partial E=(\ker E)^\circ,\quad \operatorname*{arg\,min} E=u+\ker E.
\end{equation}
\end{enumerate}
\end{lemma}
\begin{proof}
(a) Let $u^j$ and $w_j$ be given by \cref{Alg:SSC}.
Expanding $F$ at each $u^{j-1}$, summing over $j$, and using~\eqref{sweep_subgradient} and~\eqref{G_drop}, we obtain
\begin{equation}
\label{SSC_drop}
E(u^0)-E(u^+)=\frac12\sum_{j=1}^J\|R_j^{-1}w_j\|_{\bar R_j}^2
+\mathcal G(\undertilde w;u^+,\undertilde\xi)
\geq\frac12\sum_{j=1}^J\|R_j^{-1}w_j\|_{\bar R_j}^2.
\end{equation}
Since $u^+-u^0=\sum_{j=1}^J\Pi_jw_j$, \cref{Ass:local}(a) and~\eqref{SSC_drop} give
\begin{equation}
\label{sweep_length_bound}
\|u^+-u^0\|^2\leq\beta\sum_{j=1}^J\|R_j^{-1}w_j\|_{\bar R_j}^2\leq 2\beta(E(u^0)-E(u^+))
\end{equation}
for some $\beta>0$ independent of $f$.
Suppose that $c_{G,f}(M)<\infty$ and $E(u^0)-E(u)\leq M$.
By~\eqref{SSC_sublevel} and~\eqref{SSC_drop}, we have
\begin{equation}
\label{sweep_error_drop}
E(u^+)-E(u)\leq c_{G,f}(M)(E(u^0)-E(u^+)).
\end{equation}
Writing $E(u^0)-E(u^+)$ as a difference of squares, we obtain from~\eqref{sweep_length_bound} and~\eqref{sweep_error_drop}
\begin{equation}
\label{sweep_root_drop}
\|u^+-u^0\|\leq\sqrt C(\sqrt{E(u^0)-E(u)}-\sqrt{E(u^+)-E(u)}),
\end{equation}
where $C=2\beta(\sqrt{1+c_{G,f}(M)}+\sqrt{c_{G,f}(M)})^2$.
Starting from $u^{(0)}=v$ with $E(v)-E(u)\leq M$ and summing~\eqref{sweep_root_drop}, we obtain
\begin{equation*}
\sum_{n=0}^\infty\|u^{(n+1)}-u^{(n)}\|
\leq\sqrt{C(E(v)-E(u))}.
\end{equation*}
Hence $\{u^{(n)}\}$ converges, and its limit minimizes $E$ by~\eqref{sweep_error_drop} and lower semicontinuity.
This proves~\eqref{sublevel_growth}.

(b) By the proof of (a),~\eqref{sublevel_growth} holds with $M=\infty$ and $C$ independent of $f$.
Let $u'$ be another minimizer of $E$.
For $h\in\operatorname{ran}\partial E$, let $u_h$ be the minimizer of $E-\langle h,\cdot\rangle$ nearest to $u$.
Applying~\eqref{sublevel_growth} with $f+h$ in place of $f$, we get
\begin{equation*}
C^{-1}\|u_h-u\|^2
\leq E(u)-E(u_h)+\langle h,u_h-u\rangle
\leq \langle h,u_h-u\rangle
\leq\|h\|\|u_h-u\|.
\end{equation*}
Combining this estimate with the optimality of $u_h$, we obtain
\begin{equation*}
\langle h,u'-u\rangle\leq\langle h,u_h-u\rangle\leq C\|h\|^2.
\end{equation*}
By~\cite[Theorem~2]{BR:1965}, $\operatorname{ran}\partial E$ is dense in $\operatorname{dom}E^*$ and $E$ is the supremum of its supporting affine functionals.
Hence $\langle h,u'-u\rangle\leq C\|h\|^2$ for all $h\in\operatorname{dom}E^*$.
Replacing $h$ by $th$, $0<t<1$, and dividing by $t$, we get $\langle h,u'-u\rangle\leq Ct\|h\|^2$.
Letting $t \rightarrow 0$ and interchanging $u$ and $u'$, we obtain $\operatorname*{arg\,min} E=u+\ker E$ by~\eqref{kernel_dual}.

For any $z\in\operatorname{dom}\partial E$ and $h\in\partial E(z)$, we likewise have $\operatorname*{arg\,min}(E-\langle h,\cdot\rangle)=z+\ker E$.
Combining~\eqref{sublevel_growth} for $f+h$ with the representation of $E$ by its supporting affine functionals, we obtain
\begin{equation*}
E(v)=\sup_{\substack{z\in V,\\h\in\partial E(z)}}
\{E(z)+\langle h,v-z\rangle+C^{-1}\operatorname{dist}(v-z,\ker E)^2\}.
\end{equation*}
Subtracting $C^{-1}\operatorname{dist}(v,\ker E)^2$ from both sides, we obtain a supremum of affine functionals on the right-hand side, which proves~\eqref{strong_modulo} with $\mu=2C^{-1}$.

Finally, suppose that~\eqref{strong_modulo} holds.
For $h\in(\ker E)^\circ$, $E-\langle h,\cdot\rangle$ is invariant along $\ker E$ and its restriction to $(\ker E)^\perp$ is proper, lower semicontinuous, and strongly convex. It has a unique minimizer there.
This proves~\eqref{SSC_load_range}, since $\operatorname{ran}\partial E\subset\operatorname{dom}E^*\subset(\ker E)^\circ$.
\end{proof}

We are now ready to prove \cref{Thm:SSC}.

\begin{proof}[Proof of \cref{Thm:SSC}]
We first observe that $E(u^+)-E(v)$ is maximized at $v=u$.
Expanding $F$ at $u^+$ and using~\eqref{SSC_sublevel} and~\eqref{SSC_drop}, we obtain
\begin{equation}
\label{SSC_quotient}
\resizebox{\linewidth}{!}{$\displaystyle
\sup_{f\in\operatorname{ran}(A+\partial G)}c_{G,f}(\infty)=\sup_{\substack{f\in\operatorname{ran}(A+\partial G),\\u^0,v\in\operatorname{dom} G}}
\frac{\displaystyle\langle f-Au^+,v-u^+\rangle-\frac{1}{2}\|u^+-v\|_A^2+G(u^+)-G(v)}
{\displaystyle\frac{1}{2}\sum_{j=1}^J\|R_j^{-1}w_j\|_{\bar R_j}^2
+\mathcal G(\undertilde w;u^+,\undertilde\xi)}.$}
\end{equation}
Let $(v^0,\undertilde w,\undertilde\eta)\in\widetilde{\mathcal S}$ and $g\in V^*$.
Starting from $v^0$ with $g$ in place of $f$, \cref{Alg:SSC} generates the corrections $w_j$ and subgradients $\eta_j$ if and only if
\begin{equation}
\label{SSC_compat}
R_j^{-1}w_j+\eta_j=\Pi_j^t(g-Av^{j-1}),\quad 1\leq j\leq J.
\end{equation}
Necessity follows from~\eqref{sweep_subgradient}.
Since the rule for choosing $G_j$ is independent of $g$, sufficiency follows by induction from the unique solvability of~\eqref{local_problem}.

Substituting~\eqref{XZ_z} and changing the order of summation, we obtain
\begin{equation}
\label{SSC_numerator}
\sum_{j=1}^J(\langle R_j^{-1}w_j,z_j\rangle-\langle \eta_j,v_j\rangle)
=\sum_{j=1}^J\langle\Pi_j^t A(v^J-v^{j-1})-R_j^{-1}w_j-\eta_j,v_j\rangle.
\end{equation}
Take $v^j=u^j$ and $\eta_j=\xi_j$.
By~\eqref{affine_shift} and~\eqref{sweep_subgradient}, the numerator in~\eqref{SSC_primal} reduces to $E(u^+)-E(v)$ upon substitution of~\eqref{SSC_numerator}, independently of the decomposition.
Moreover, the denominators in~\eqref{SSC_primal} and~\eqref{SSC_quotient} coincide.
Hence $c_G$ is bounded below by the right-hand side of~\eqref{SSC_quotient}.

It remains to prove the reverse inequality.
Fix $f\in\operatorname{ran}(A+\partial G)$.
We may assume that the right-hand side of~\eqref{SSC_constant_relation} is finite, so that $\operatorname{ran}(A+\partial G)=f+(\ker E)^\circ$ by \cref{Lem:SSC_growth}(b).
Take any $(v^0,\undertilde w,\undertilde\eta)\in\widetilde{\mathcal S}$ and $v\in\operatorname{dom}G$.
By~\eqref{affine_shift}, replacing $\{v_j\}_{j=1}^J$ by $\{v_j+\phi_j\}_{j=1}^J$ with $\phi_j\in V_j$ and $\sum_j\Pi_j\phi_j\in\ker E$ changes the numerator in~\eqref{SSC_primal} by
\begin{equation*}
-\sum_{j=1}^J\langle R_j^{-1}w_j+\eta_j+\Pi_j^t(Av^{j-1}-f),\phi_j\rangle.
\end{equation*}
If this expression is nonzero for some $\{\phi_j\}_{j=1}^J$, taking arbitrary scalar multiples of $\{\phi_j\}_{j=1}^J$ yields $-\infty$ for the infimum in~\eqref{SSC_primal}.
Otherwise, since the sum map in~\eqref{space_decomposition} has a bounded right inverse, there exists $h\in(\ker E)^\circ$ such that
\begin{equation*}
R_j^{-1}w_j+\eta_j+\Pi_j^t(Av^{j-1}-f)=\Pi_j^t h,\quad 1\leq j\leq J.
\end{equation*}
That is,~\eqref{SSC_compat} holds with $g=f+h\in\operatorname{ran}(A+\partial G)$.
Hence the quotient corresponding to this choice of $g$ is bounded above by the right-hand side of~\eqref{SSC_quotient}, which completes the proof.
\end{proof}

We now show that \cref{Thm:SSC} recovers the Xu--Zikatanov identity~\cite{XZ:2002} for semidefinite problems~\cite{LWXZ:2008,PX:2025}.
Let $G=G_j=0$, write $c_0$ for $c_G$, and denote by $B$ the linear successive subspace correction operator, i.e., $u^+=u^0+B(f-Au^0)$.
Then the Xu--Zikatanov identity reads as
\begin{equation}
\|I-BA\|_A^2=\frac{c_0}{1+c_0},
\quad
c_0=\sup_{\substack{v\in V,\\\|v\|_A=1}}\inf_{\substack{v_j\in V_j,\\\sum_j\Pi_jv_j\in v+\ker A}}
\sum_{j=1}^J\|z_j\|_{\bar R_j^{-1}}^2,
\label{SSC_XZ}
\end{equation}
where $z_j$ is defined in~\eqref{XZ_z}.
Since $u^+-u=(I-BA)(u^0-u)$ and $E(v)-E(u)=\frac12\|v-u\|_A^2$, \cref{Thm:SSC} gives the first equality in~\eqref{SSC_XZ}.

To derive the expression for $c_0$, we note that $\ker E=\ker A$, $\eta_j=0$, and $\mathcal G=0$ in~\eqref{SSC_primal}.
Moreover, $v^J-v$ and $\undertilde w$ can be chosen independently.
For $c>0$, we write $v$ for $v^J-v$ and replace $w_j$ by $c^{-1}R_j\bar R_j^{-1}w_j$.
Completing the square, we see that $c_0\leq c$ if and only if
\begin{equation*}
\sup_{w_j\in V_j}\inf_{\substack{v_j\in V_j,\\\sum_j\Pi_jv_j\in v+\ker A}}
\sum_{j=1}^J(\|z_j\|_{\bar R_j^{-1}}^2-\|z_j-w_j\|_{\bar R_j^{-1}}^2)
\leq c\|v\|_A^2,\quad v\in V.
\end{equation*}
By homogeneity, it suffices to consider $\|v\|_A=1$ since we can take $v_j=0$ for all $j$ if $v\in\ker A$.
Dropping the second term in each summand gives the infimum in~\eqref{SSC_XZ} as an upper bound for the left-hand side.
For the reverse inequality, let $\undertilde{\bar z}$ be the minimizer of $\sum_{j=1}^J\|z_j\|_{\bar R_j^{-1}}^2$ over the closure of the affine space of admissible $\{z_j\}_{j=1}^J$.
Taking $w_j=\bar z_j$ for all $j$, the sum on the left-hand side equals $\sum_{j=1}^J\|\bar z_j\|_{\bar R_j^{-1}}^2$ for every admissible decomposition.
This proves the second equality in~\eqref{SSC_XZ}.

\subsection{Stable decompositions}
\label{Sec:stable}
For a path $(v^0,\undertilde w)\in\mathcal S$ and $v\in\operatorname{dom}G$, we write the constraint on $\{v_j\}_{j=1}^J$ in~\eqref{SSC_primal} as
\begin{equation}
\label{comparison_sum}
\sum_{j=1}^J\Pi_j v_j=v^J-v+\phi,\quad \phi\in\ker E.
\end{equation}
By~\eqref{space_decomposition}, such a decomposition always exists.
We estimate $c_G$ by bounding the cost of the corrections $w_j-v_j$ from $v^0$ to $v-\phi$ and comparing the two terms involving $\mathcal G$ in~\eqref{SSC_primal}.

Let $\tau_0$ be the supremum of all $\tau\in[0,1]$ such that, for any $(v^0,\undertilde w)\in\mathcal S$ and $v\in\operatorname{dom}G$, there exists a decomposition~\eqref{comparison_sum} satisfying
\begin{subequations}
\label{path_decomposition}
\begin{gather}
\label{path_G}
(1-\tau)\mathcal G(\undertilde w;v^J,\undertilde\eta)
+\tau\mathcal G(\undertilde v;v^J,\undertilde\eta)\geq0
\quad\text{for all }\eta_j\in\partial G_j(w_j),\\
\label{path_cost}
\tau\sum_{j=1}^J\|R_j^{-1}(w_j-v_j)\|_{\bar R_j}^2
\leq\|v-v^0\|_A^2+\sum_{j=1}^J\|R_j^{-1}w_j\|_{\bar R_j}^2.
\end{gather}
\end{subequations}
The last sum in~\eqref{path_cost} allows the local problems to depend on the preceding corrections.
One can verify by~\eqref{affine_shift}, convexity, weak compactness, and weak lower semicontinuity that the set of such $\tau$ is $[0,\tau_0]$.

\begin{remark}
\label[remark]{Rem:tau_affine}
Suppose that the local problems satisfy \cref{Ass:local} and that, for some $\tau>1$, every $(v^0,\undertilde w)\in\mathcal S$ and $v\in\operatorname{dom}G$ admit a decomposition~\eqref{comparison_sum} satisfying~\eqref{path_G} and~\eqref{path_cost}.
Then one can show that $\operatorname{dom}G$ is a closed affine subspace and $G$ is affine on $\operatorname{dom}G$.
Thus, after a translation,~\eqref{model} reduces to a linear problem on a closed subspace.
We omit the proof.
We therefore restrict $\tau$ to $[0,1]$.
\end{remark}

In the applications, it is often simpler to verify~\eqref{path_G} at $\tau=1$.
By the subgradient inequality~\eqref{subgradient} at $w_j$, it suffices to have
\begin{equation}
\label{comparison_G}
\sum_{j=1}^J(G_j(w_j-v_j)-G_j(w_j))
\leq G(v-\phi)-G(v^J).
\end{equation}
If each $G_j$ is exact, the sum of the $G_j(w_j)$ telescopes, and~\eqref{comparison_G} reduces to
\begin{equation}
\label{path_exact}
\sum_{j=1}^JG_j(w_j-v_j)\leq G(v-\phi)-G(v^0)
\end{equation}
(cf.~\cite{BK:2012,Tai:2003}).
The choice of $\tau$ then depends only on the estimate in~\eqref{path_cost}.

To account for inexact local problems, we use the following form of the strengthened Cauchy--Schwarz inequality.
Let $\gamma>0$ be such that for all $v_j,w_j\in V_j$, $1\leq j\leq J$,
\begin{equation}
\label{fixed_interaction}
\sum_{j=1}^J\left\langle R_j^{-1}v_j+\Pi_j^t A\sum_{i<j}\Pi_iv_i,w_j\right\rangle
\leq\frac12\sum_{j=1}^J\|R_j^{-1}v_j\|_{\bar R_j}^2
+\frac{\gamma}{2}\sum_{j=1}^J\|R_j^{-1}w_j\|_{\bar R_j}^2.
\end{equation}
Such a $\gamma$ exists since the bilinear form on the left of~\eqref{fixed_interaction} is bounded and the sums of squares on the right define equivalent squared norms on $\prod_{j=1}^JV_j$ by \cref{Ass:local}(a).
In particular, if $R_j=A_j^{-1}$ for all $j$, then $\bar R_j=A_j^{-1}$ and~\eqref{fixed_interaction} is equivalent to
\begin{equation}
\label{space_interaction}
\left|\sum_{j=1}^J\sum_{i=1}^j\langle Ax_i,y_j\rangle\right|
\leq\sqrt{\gamma}
\left(\sum_{i=1}^J\|x_i\|_A^2\right)^{\frac12}
\left(\sum_{j=1}^J\|y_j\|_A^2\right)^{\frac12},\quad x_i\in\Pi_iV_i,\quad y_j\in\Pi_jV_j.
\end{equation}
Such strengthened Cauchy--Schwarz inequalities are discussed in, e.g.,~\cite{TW:2005,Xu:1992}.

A positive $\tau_0$ gives the following upper bound for $c_G$.

\begin{proposition}
\label{Prop:path_estimate}
Suppose that the local problems satisfy \cref{Ass:local}.
Assume that $\tau_0$ defined by~\eqref{path_decomposition} is positive and let $\gamma>0$ satisfy~\eqref{fixed_interaction}.
Then the constant $c_G$ in \cref{Thm:SSC} satisfies
\begin{equation}
\label{path_upper}
c_G\leq\frac{\max\{\gamma,1-\tau_0\}}{\tau_0}.
\end{equation}
\end{proposition}
\begin{proof}
Take any $(v^0,\undertilde w,\undertilde\eta)\in\widetilde{\mathcal S}$ and $v\in\operatorname{dom}G$.
Let $\{v_j\}_{j=1}^J$ be a decomposition~\eqref{comparison_sum} satisfying~\eqref{path_decomposition} with $\tau=\tau_0$.
We expand the numerator in~\eqref{SSC_primal} using~\eqref{XZ_z},~\eqref{comparison_sum}, and the definition of $\bar R_j$ in \cref{Ass:local}(a) to obtain
\begin{equation}
\label{fixed_test}
\resizebox{\linewidth}{!}{$\displaystyle
\sum_{j=1}^J\left\langle R_j^{-1}w_j+\Pi_j^tA\sum_{i<j}\Pi_iw_i,w_j-v_j\right\rangle
-\frac12\|v-v^0\|_A^2
-\frac12\sum_{j=1}^J\|R_j^{-1}w_j\|_{\bar R_j}^2
-\mathcal G(\undertilde v;v^J,\undertilde\eta).$}
\end{equation}
Using~\eqref{path_cost} and applying~\eqref{fixed_interaction} to $\{w_j\}_{j=1}^J$ and $\{\frac{\tau(w_j-v_j)}{\gamma}\}_{j=1}^J$, we obtain
\begin{equation}
\label{path_smooth}
\sum_{j=1}^J\left\langle R_j^{-1}w_j+\Pi_j^t A\sum_{i<j}\Pi_iw_i,w_j-v_j\right\rangle
\leq\frac12\|v-v^0\|_A^2
+\frac{\gamma+\tau}{2\tau}\sum_{j=1}^J\|R_j^{-1}w_j\|_{\bar R_j}^2.
\end{equation}
Combining~\eqref{path_G},~\eqref{fixed_test}, and~\eqref{path_smooth}, we bound the numerator from above by
\begin{equation}
\label{path_numerator}
\frac{\gamma}{2\tau}\sum_{j=1}^J\|R_j^{-1}w_j\|_{\bar R_j}^2
+\frac{1-\tau}{\tau}\mathcal G(\undertilde w;v^J,\undertilde\eta).
\end{equation}
By~\eqref{G_drop}, both terms in the denominator of~\eqref{SSC_primal} are nonnegative. Thus~\eqref{path_upper} follows from~\eqref{path_numerator}.
\end{proof}

\subsection{Lower bounds for constrained problems}
\label{Sec:fixed_constraints}
Here we consider the special case where $G=\chi_K$ for a nonempty closed convex set $K$.
Such problems arise as variational inequalities in many applications (see, e.g.,~\cite{BTW:2003,Park:2024VI,Tai:2003}).
In this case, we derive lower bounds for $c_G$ in terms of stable decompositions.

If $G_j=\chi_{K_j}$ for closed convex sets $K_j$, we may replace~\eqref{path_G} by the stronger condition
\begin{equation}
\label{path_feasible}
\tau(w_j-v_j)\in K_j,\quad 1\leq j\leq J.
\end{equation}
Indeed, by the subgradient inequality~\eqref{subgradient} at $w_j$,~\eqref{path_G} follows from~\eqref{path_feasible}.
In the following analysis of local constraints, we define $\tau_0$ as in~\eqref{path_decomposition} with~\eqref{path_G} replaced by~\eqref{path_feasible}.
The admissible values again form $[0,\tau_0]$, and \cref{Prop:path_estimate} remains valid.

Suppose first that $G_j=\chi_{K_j(v^0)}$, where $K_j(v^0)$ depends only on the initial iterate $v^0$ and not on the preceding corrections $w_1,\dots,w_{j-1}$.
Taking $w_j=0$ for all $j$ in~\eqref{comparison_sum},~\eqref{path_cost}, and~\eqref{path_feasible}, we obtain
\begin{equation}
\label{fixed_decomposition}
\sum_{j=1}^J\Pi_j v_j\in v^0-v+\ker E,\quad
-\tau v_j\in K_j(v^0),\quad
\tau\sum_{j=1}^J\|R_j^{-1}v_j\|_{\bar R_j}^2\leq\|v-v^0\|_A^2.
\end{equation}
Conversely, we obtain~\eqref{comparison_sum},~\eqref{path_cost}, and~\eqref{path_feasible} along every path starting at $v^0$ by replacing $v_j$ in a decomposition~\eqref{fixed_decomposition} by $v_j+w_j$.

In this case, an upper bound on $\tau_0$ yields a lower bound on $c_G$.

\begin{proposition}
\label{Prop:fixed_constraints}
Suppose that the local problems satisfy \cref{Ass:local} with $G=\chi_K$ and $G_j=\chi_{K_j(v^0)}$, where each $K_j(v^0)$ depends only on $v^0$.
Let $c_G$ be as in \cref{Thm:SSC} and let $\tau_0$ be the supremum of all $\tau\in[0,1]$ such that any $v^0,v\in K$ admit a decomposition~\eqref{fixed_decomposition}.
If $\tau_0=0$, then $c_G=\infty$. Otherwise,
\begin{equation}
\label{fixed_estimate}
c_G\geq\frac{(1-\tau_0)^2}{4\tau_0}.
\end{equation}
\end{proposition}
\begin{proof}
Suppose that $c_G<\infty$.
We first derive a bound for the sum in~\eqref{fixed_decomposition} by duality.
Take any $v^0,v\in K$ and $q\in(\sqrt{\frac{c_G}{1+c_G}},1)$, and define
\begin{equation}
\label{fixed_functional}
\Psi(z)=\frac12\|z\|_A^2+\frac{q}{2(1+q)}
\inf_{\substack{v_j\in K_j(v^0),\\\sum_j\Pi_jv_j\in z+\ker E}}
\sum_{j=1}^J\|R_j^{-1}v_j\|_{\bar R_j}^2.
\end{equation}
The functional $\Psi$ is proper and convex since $0\in K_j(v^0)$ and the sets $K_j(v^0)$ are convex.
By \cref{Ass:local}(a), bounded values of the sum in~\eqref{fixed_functional} give bounded tuples $\undertilde v$.
Hence weak compactness and weak lower semicontinuity imply that $\Psi$ is lower semicontinuous and the infimum is attained whenever finite.

For $f=Av^0$, we may take $u=v^0$ in~\eqref{optimality}.
By \cref{Lem:SSC_growth}(b) and~\eqref{SSC_constant_relation}, a minimizer also exists for $f=Av^0+g$ with any $g\in(\ker E)^\circ$.
By \cref{Thm:SSC} with $u^0=v^0$, we have $E(u^0)-E(u^+)\geq(1-q^2)(E(u^0)-E(v))$.
Adding $q$ times~\eqref{SSC_drop} and dividing by $1+q$, we obtain
\begin{equation*}
\langle g,u^+-v^0\rangle-\frac12\|u^+-v^0\|_A^2
-\frac{q}{2(1+q)}\sum_{j=1}^J\|R_j^{-1}w_j\|_{\bar R_j}^2
\geq(1-q)(E(v^0)-E(v)).
\end{equation*}
Since $w_j\in K_j(v^0)$, it follows that
\begin{equation}
\label{fixed_conjugate}
\Psi^*(g)\geq(1-q)\left(\langle g,v-v^0\rangle-\frac12\|v-v^0\|_A^2\right).
\end{equation}
For $g\notin(\ker E)^\circ$,~\eqref{fixed_conjugate} holds since $\Psi$ is invariant under translations by $\ker E$.
By~\eqref{fixed_conjugate} and the Fenchel--Moreau theorem~\cite[Theorem~13.32]{BC:2011},
\begin{equation*}
\Psi((1-q)(v-v^0))\leq\frac{1-q}{2}\|v-v^0\|_A^2.
\end{equation*}
Hence, taking a minimizing decomposition $\{v_j\}_{j=1}^J$ in~\eqref{fixed_functional} with $z=(1-q)(v-v^0)$, we obtain
\begin{equation*}
\sum_{j=1}^J\|R_j^{-1}v_j\|_{\bar R_j}^2\leq(1-q^2)\|v-v^0\|_A^2.
\end{equation*}
Since $\frac{v_j}{1+q}\in K_j(v^0)$ by convexity, $\{-\frac{v_j}{1-q}\}_{j=1}^J$ satisfies~\eqref{fixed_decomposition} with $\tau=\frac{1-q}{1+q}$.
Since $v^0,v$ were arbitrary, letting $q$ decrease to $\sqrt{\frac{c_G}{1+c_G}}$ gives
\begin{equation*}
\tau_0\geq\frac{1}{(\sqrt{1+c_G}+\sqrt{c_G})^2}>0,
\end{equation*}
which yields~\eqref{fixed_estimate}.
\end{proof}

Combining \cref{Prop:path_estimate,Prop:fixed_constraints}, we see that $c_G<\infty$ if and only if $\tau_0>0$.
In this case, $1+c_G\simeq\tau_0^{-1}$ provided that $\gamma\lesssim1$ in~\eqref{fixed_interaction}.

We next derive an alternative lower bound for $c_G$ independent of the local constraints, which is particularly useful when $K_j$ depends on the preceding corrections $w_1,\dots,w_{j-1}$ as well as the initial iterate $v^0$.
For $p\in V^*$ attaining its maximum on $K$, set
\begin{equation}
\label{restricted_space}
K_p=\operatorname*{arg\,max}_{v\in K}\langle p,v\rangle,\quad
W_p=\operatorname{span}(K_p-K_p).
\end{equation}
The space $W_p$ describes the directions of feasible displacements within $K_p$.
By convexity, every $w\in W_p$ is a multiple of a difference of two points in $K_p$.

The following proposition gives a lower bound for $c_G$ in terms of the subspaces $\Pi_jV_j\cap W_p$.

\begin{proposition}
\label{Prop:SSC_necessary}
Suppose that the local problems satisfy \cref{Ass:local} with $G=\chi_K$ and that $c_G<\infty$ in \cref{Thm:SSC}.
For any $p\in V^*$ with $K_p\ne\emptyset$ and any $w\in W_p$ as in~\eqref{restricted_space}, we have
\begin{equation}
\label{restricted_bound}
\frac{\|w\|_A^2}{(\sqrt{1+c_G}+\sqrt{c_G})^2}
\leq\sum_{j=1}^J
\sup_{\substack{w_j\in V_j,\\\Pi_jw_j\in W_p}}
\frac{\langle Aw,\Pi_jw_j\rangle^2}{\|R_j^{-1}w_j\|_{\bar R_j}^2}.
\end{equation}
\end{proposition}
\begin{proof}
By homogeneity, it suffices to consider $w=u-u^0$ with $u,u^0\in K_p$.
Take $f=Au+tp$ with $t>0$ and apply \cref{Alg:SSC} with initial iterate $u^0$. Then $u$ minimizes $E$ and
\begin{equation}
\label{restricted_energy}
E(v)-E(u)=\frac12\|v-u\|_A^2+t\langle p,u-v\rangle,\quad v\in K.
\end{equation}
Since $u^0\in K_p$, we have $E(u^0)-E(u)=\frac12\|w\|_A^2$.
By~\eqref{SSC_drop} and \cref{Ass:local}(a), the corrections $w_j$ are bounded independently of $t$.
Moreover,~\eqref{restricted_energy} and monotonicity give
\begin{equation*}
0\leq t\langle p,u-u^j\rangle\leq E(u^j)-E(u)\leq\frac12\|w\|_A^2,\quad 1\leq j\leq J.
\end{equation*}
Along a subsequence as $t\to\infty$, let $w_j$ converge weakly to $\bar w_j$.
Since $K$ is weakly closed and $\langle p,u^j\rangle\to\langle p,u\rangle$, every $u^j$ converges weakly along this subsequence to a point in $K_p$.
Thus $\Pi_j\bar w_j\in K_p-K_p\subset W_p$.

Set $\bar w=\sum_{j=1}^J\Pi_j\bar w_j$ and $q=\sqrt{\frac{c_G}{1+c_G}}$.
By \cref{Thm:SSC},~\eqref{SSC_drop},~\eqref{restricted_energy}, and weak lower semicontinuity,
\begin{equation}
\label{restricted_limit}
\|w-\bar w\|_A\leq q\|w\|_A,\quad
\sum_{j=1}^J\|R_j^{-1}\bar w_j\|_{\bar R_j}^2
\leq\|w\|_A^2-\|w-\bar w\|_A^2.
\end{equation}
Testing the local suprema in~\eqref{restricted_bound} with the nonzero $\bar w_j$ and completing the square, we bound $(1+q)^2$ times the right-hand side from below by
\begin{equation*}
2(1+q)\langle Aw,\bar w\rangle-\sum_{j=1}^J\|R_j^{-1}\bar w_j\|_{\bar R_j}^2
\geq\|\bar w+qw\|_A^2-q^2\|w\|_A^2
\geq(1-q^2)\|w\|_A^2,
\end{equation*}
where we used~\eqref{restricted_limit} and $\|\bar w+qw\|_A\geq(1+q)\|w\|_A-\|w-\bar w\|_A$.
Since $\frac{1+q}{1-q}=(\sqrt{1+c_G}+\sqrt{c_G})^2$, this proves~\eqref{restricted_bound}.
\end{proof}

\begin{remark}
\label[remark]{Rem:restricted_projection}
Suppose that $R_j=A_j^{-1}$ for all $j$.
Let $P_{j,p}$ be the $A$-orthogonal projection onto $\overline{\Pi_jV_j\cap W_p}$.
For $\Pi_jw_j\in W_p$, we have $\langle Aw,\Pi_jw_j\rangle=\langle AP_{j,p}w,\Pi_jw_j\rangle$ and $\|R_j^{-1}w_j\|_{\bar R_j}=\|\Pi_jw_j\|_A$. Hence the $j$th supremum in \cref{Prop:SSC_necessary} equals $\|P_{j,p}w\|_A^2$ by density.
Thus~\eqref{restricted_bound} reads
\begin{equation*}
\frac{\|w\|_A^2}{(\sqrt{1+c_G}+\sqrt{c_G})^2}
\leq\sum_{j=1}^J\|P_{j,p}w\|_A^2,\quad w\in W_p.
\end{equation*}
Hence a lower bound for $c_G$ follows by finding a correction in $W_p$ whose projections have small total energy relative to its own energy.
\end{remark}

\section{Convergence without a uniform contraction factor}
\label{Sec:Semidefinite}
When the constant $c_G$ in \cref{Thm:SSC} is infinite, the sharp energy contraction factor of \cref{Alg:SSC} is one.
In this section, we show that \cref{Alg:SSC} still converges in energy under a mild condition.
We also derive a sublinear convergence rate in energy.

\subsection{Energy error after one sweep}
\label{Sec:sweep_error}
In \cref{Prop:path_estimate}, we bounded the cost of the corrections from $v^0$ to $v-\phi$ by~\eqref{path_cost}.
Here we estimate the error at $v^J$ directly using the $z_j$ in \cref{Thm:SSC}, retaining only~\eqref{path_G} at $\tau=1$.

For $(v^0,\undertilde w)\in\mathcal S$ and $v\in\operatorname{dom} G$, let
\begin{equation}
\label{comparison}
\mathcal C(v^0,\undertilde w;v)
=\left\{\undertilde v:\sum_{j=1}^J\Pi_jv_j\in v^J-v+\ker E,\ \mathcal G(\undertilde v;v^J,\undertilde\eta)\geq0\text{ for all }\eta_j\in\partial G_j(w_j)\right\},
\end{equation}
where $\mathcal G$ is defined in~\eqref{G_difference}.
By the subgradient inequality~\eqref{subgradient}, any decomposition~\eqref{comparison_sum} satisfying~\eqref{comparison_G} belongs to $\mathcal C(v^0,\undertilde w;v)$.

The following estimate extends the argument in~\cite{BK:2012} and recovers the sharp estimate in the linear case.

\begin{lemma}
\label{Lem:SSC_bound}
Suppose that the local problems satisfy \cref{Ass:local}.
Let $w_j$ and $u^+$ be given by \cref{Alg:SSC} with initial iterate $u^0$.
Let $u$ be a minimizer of the model problem~\eqref{model} and suppose that $\undertilde v\in\mathcal C(u^0,\undertilde w;u)$. Then
\begin{equation}
\label{sweep_comparison}
\left(E(u^+)-E(u)+\frac12\|u^+-u\|_A^2\right)^2
\leq 2(E(u^0)-E(u^+))\sum_{j=1}^J\|z_j\|_{\bar R_j^{-1}}^2,
\end{equation}
where $\mathcal C(u^0,\undertilde w;u)$ and $z_j$ are defined in~\eqref{comparison} and~\eqref{XZ_z}, respectively.
\end{lemma}
\begin{proof}
Take any $v\in\operatorname{dom}G$ and $\undertilde v\in\mathcal C(u^0,\undertilde w;v)$.
As in the proof of \cref{Thm:SSC}, the numerator in~\eqref{SSC_primal} with $v^j=u^j$ and $\eta_j=\xi_j$ is $E(u^+)-E(v)$.
Since $\mathcal G(\undertilde v;u^+,\undertilde\xi)\geq0$ by~\eqref{comparison}, we have
\begin{equation}
\label{SSC_error_identity}
E(u^+)-E(v)+\frac12\|u^+-v\|_A^2
\leq\sum_{j=1}^J\langle R_j^{-1}w_j,z_j\rangle.
\end{equation}
For $v=u$, the left-hand side of~\eqref{SSC_error_identity} is nonnegative. Hence~\eqref{sweep_comparison} follows from~\eqref{SSC_drop} and the Cauchy--Schwarz inequality.
\end{proof}

For $G=G_j=0$ and $c_0<\infty$,~\eqref{SSC_XZ} bounds the infimum of the sum in~\eqref{sweep_comparison} over $\mathcal C(u^0,\undertilde w;u)$ by $c_0\|u^+-u\|_A^2$.
Since $\|u^+-u\|_A^2=2(E(u^+)-E(u))$, this gives the sharp estimate
\begin{equation*}
E(u^+)-E(u)\leq\frac{c_0}{1+c_0}(E(u^0)-E(u)).
\end{equation*}

\subsection{Convergence in energy}
\label{Sec:energy_convergence}
For nonsmooth problems, subspace correction methods may fail to converge to a minimizer even with exact local problems~\cite{LN:2017,WK:2003}.
We deduce convergence in energy from \cref{Lem:SSC_bound} by bounding the sum in~\eqref{sweep_comparison} in terms of the distance to the solution set in the Hilbert space norm.

\begin{theorem}
\label{Thm:SSC_convergence}
Suppose that the local problems satisfy \cref{Ass:local} and let $\{u^{(n)}\}$ be generated by \cref{Alg:SSC}.
\begin{enumerate}[(a)]
\item The sequence $\{E(u^{(n)})\}$ is nonincreasing and convergent, and
\begin{equation}
\label{SSC_summability}
\sum_{n=0}^\infty\|u^{(n+1)}-u^{(n)}\|^2<\infty.
\end{equation}
\item Let $M\in(0,\infty]$. Suppose that there exists $C>0$ such that for any $(v^0,\undertilde w)\in\mathcal S$ with $E(u)<E(v^J)\leq E(v^0)\leq E(u)+M$, we have
\begin{equation}
\label{SSC_norm_decomposition}
\inf_{\substack{u'\in\operatorname*{arg\,min} E,\\\undertilde v\in\mathcal C(v^0,\undertilde w;u')}}
\sum_{j=1}^J\|z_j\|_{\bar R_j^{-1}}^2
\leq C\left(1+\operatorname{dist}(v^J,\operatorname*{arg\,min} E)^2+\sum_{j=1}^J\|R_j^{-1}w_j\|_{\bar R_j}^2\right),
\end{equation}
where $\mathcal S$, $\mathcal C(v^0,\undertilde w;u')$, and $z_j$ are defined in~\eqref{SSC_path},~\eqref{comparison}, and~\eqref{XZ_z}, respectively.
If $E(u^{(0)})-E(u)\leq M$, then
\begin{equation}
\label{SSC_energy_convergence}
\lim_{n\to\infty} E(u^{(n)})=E(u),\quad
\lim_{n\to\infty}\|u^{(n)}-u\|_A=0,
\end{equation}
and every weak limit point of $\{u^{(n)}\}$ is a minimizer of $E$.
\end{enumerate}
\end{theorem}
\begin{proof}
(a) By~\eqref{SSC_drop}, the energy values decrease and are bounded below by $E(u)$.
Summing~\eqref{sweep_length_bound} over the sweeps yields~\eqref{SSC_summability}.

(b) By the Cauchy--Schwarz inequality and~\eqref{SSC_summability}, we have
\begin{equation}
\label{SSC_distance_bound}
\|u^{(n)}-u\|^2\leq 2\|u^{(0)}-u\|^2+2n\sum_{k=0}^{n-1}\|u^{(k+1)}-u^{(k)}\|^2=O(n).
\end{equation}
Taking the infimum in the estimate of \cref{Lem:SSC_bound} over the decompositions and minimizers and using~\eqref{SSC_drop} and~\eqref{SSC_norm_decomposition} whenever $E(u^+)>E(u)$, we obtain
\begin{equation}
\label{SSC_energy_convergence_estimate}
\resizebox{\linewidth}{!}{$\displaystyle
(E(u^+)-E(u))^2\leq 2C(E(u^0)-E(u^+))
(1+\operatorname{dist}(u^+,\operatorname*{arg\,min} E)^2+2(E(u^0)-E(u^+))).$}
\end{equation}
Here $E(u^0)-E(u^+)\leq E(u^{(0)})-E(u)$.
With $u^0=u^{(n)}$ and $u^+=u^{(n+1)}$,~\eqref{SSC_distance_bound} bounds the right-hand side of~\eqref{SSC_energy_convergence_estimate} by a constant times $(n+1)(E(u^{(n)})-E(u^{(n+1)}))$.
Since $\sum_{n=0}^\infty(E(u^{(n)})-E(u^{(n+1)}))<\infty$ and $\sum_{n=0}^\infty(n+1)^{-1}=\infty$, we have
\begin{equation*}
\liminf_{n\to\infty}(n+1)(E(u^{(n)})-E(u^{(n+1)}))=0.
\end{equation*}
Thus $E(u^{(n)})\to E(u)$ by monotonicity, and~\eqref{growth} gives the second assertion in~\eqref{SSC_energy_convergence}.
The assertion on weak limit points follows from the weak lower semicontinuity of $E$.
\end{proof}

Condition~\eqref{SSC_norm_decomposition} requires $\mathcal C(v^0,\undertilde w;u')\ne\emptyset$ for at least one minimizer $u'$ on each path under consideration.
The condition in~\cite[Assumption~4.1]{Park:2020} uses the local functionals at a common point, while~\eqref{SSC_norm_decomposition} evaluates them successively along a path.
For $G=G_j=0$, the bounded right inverse of the sum map in~\eqref{space_decomposition} bounds the left-hand side of~\eqref{SSC_norm_decomposition} by $C\operatorname{dist}(v^J,u+\ker A)^2$.
Thus \cref{Thm:SSC_convergence} yields convergence in the $A$-seminorm even when $\operatorname{ran}A$ is not closed (cf.~\cite[Theorem~4.7]{XZ:2002}).

\begin{remark}
\label[remark]{Rem:nonoptimal_fixed_points}
The condition in~\cite[Assumption~4.1]{Park:2020} fails in the counterexamples in~\cite{LN:2017,WK:2003}.
If all local corrections vanish at $v^0\notin\operatorname*{arg\,min} E$, then $\mathcal C(v^0,0;u)=\emptyset$ for every minimizer $u$.
Indeed, any such decomposition would give $E(v^0)=E(u)$ by \cref{Lem:SSC_bound}.
\end{remark}

\subsection{Sublinear convergence rate}
\label{Sec:sublinear}
The bound in~\eqref{SSC_norm_decomposition} may grow with the iteration number.
We now show that a uniform bound on the same infimum yields an $O(n^{-1})$ convergence rate (cf.~\cite{CTWY:2015}).

\begin{theorem}
\label{Thm:semidefinite}
Suppose that the local problems satisfy \cref{Ass:local} and let $\{u^{(n)}\}$ be generated by \cref{Alg:SSC}.
Let $M\in(0,\infty]$. Suppose that there exists $C\geq0$ such that for any $(v^0,\undertilde w)\in\mathcal S$ with $E(u)<E(v^J)\leq E(v^0)\leq E(u)+M$, we have
\begin{equation}
\label{semidefinite_comparison}
\inf_{\substack{u'\in\operatorname*{arg\,min} E,\\\undertilde v\in\mathcal C(v^0,\undertilde w;u')}}
\sum_{j=1}^J\|z_j\|_{\bar R_j^{-1}}^2\leq C,
\end{equation}
where $\mathcal S$, $\mathcal C(v^0,\undertilde w;u')$, and $z_j$ are defined in~\eqref{SSC_path},~\eqref{comparison}, and~\eqref{XZ_z}, respectively.
If $E(u^{(0)})-E(u)\leq M$, then
\begin{equation}
\label{semidefinite_rate}
E(u^{(n)})-E(u)\leq
\frac{\displaystyle 2(E(u^{(0)})-E(u))+2C\left(n+\sum_{k=1}^n\frac{1}{k}\right)}
{\displaystyle (n+1)(n+2)},\quad n\geq1.
\end{equation}
\end{theorem}
\begin{proof}
By~\eqref{SSC_drop}, $E(u^{(k)})\leq E(u^{(k-1)})\leq E(u)+M$.
Taking the infimum in the estimate of \cref{Lem:SSC_bound} and applying~\eqref{semidefinite_comparison} whenever $E(u^{(k)})>E(u)$, we obtain
\begin{equation}
\label{semidefinite_recurrence}
(E(u^{(k)})-E(u))^2\leq2C(E(u^{(k-1)})-E(u^{(k)})),\quad k\geq1.
\end{equation}
Taking square roots in~\eqref{semidefinite_recurrence} and applying the elementary inequality $2ab\leq ka^2+\frac{b^2}{k}$, we obtain
\begin{equation}
\label{semidefinite_weighted}
(k+2)(E(u^{(k)})-E(u))\leq k(E(u^{(k-1)})-E(u))+\frac{2C}{k}.
\end{equation}
We obtain~\eqref{semidefinite_rate} by multiplying~\eqref{semidefinite_weighted} by $k+1$ and summing over $k=1,\dots,n$.
\end{proof}

\begin{remark}
\label[remark]{Rem:bounded_sublevel}
Suppose that~\eqref{SSC_norm_decomposition} holds, $E(u^{(0)})-E(u)\leq M$, and the initial sublevel set is bounded.
Then the factor in parentheses on the right-hand side of~\eqref{SSC_energy_convergence_estimate} is uniformly bounded along the iterates.
Hence~\eqref{semidefinite_rate} and~\eqref{semidefinite_recurrence} hold for some $C>0$.
\end{remark}

\section{The block Gauss--Seidel method}
\label{Sec:Block}
In this section, we consider the block Gauss--Seidel method, which is an elementary example of the successive subspace correction method~\cite{JPX:2025,XZ:2017}.
In convex optimization, the block Gauss--Seidel method is often referred to as block coordinate descent and has been studied extensively in the literature; see, e.g.,~\cite{BT:2013,CP:2015,LST:2019,Tseng:2001}.
We deduce the sharp energy contraction factor and convergence estimates for the block Gauss--Seidel method from the results in \cref{Sec:SSC,Sec:Semidefinite}.
Using the block separable structure, we further compare its contraction factor with that of the corresponding linear method and characterize uniform contraction.

In the block Gauss--Seidel method, we consider~\eqref{model} with
\begin{equation*}
V=V_1\times\cdots\times V_J,\quad G(v)=\sum_{j=1}^J G^j(v_j),
\end{equation*}
where each $G^j\colon V_j\to\overline{\mathbb R}$ is proper, lower semicontinuous, and convex.
We take $\Pi_j$ to be the canonical injections and choose $R_j$ satisfying \cref{Ass:local}(a).
At the current iterate $v$, we set
\begin{equation*}
G_j(z)=G(v+\Pi_jz)-G(v)=G^j(v_j+z)-G^j(v_j),\quad z\in V_j.
\end{equation*}
We write
\begin{equation}
\label{block_splitting}
A=D+L+L^t,\quad R=\operatorname{diag}(R_1,\dots,R_J),\quad \bar R=R+R^t-R^tDR,
\end{equation}
where $D$ and $L$ are the block diagonal and strictly lower block triangular parts of $A$, respectively.
By~\eqref{sweep_subgradient}, we have $\xi_j\in\partial G^j(u_j^+)$.
Thus \cref{Alg:SSC} reads
\begin{equation}
\label{block_algorithm}
(R^{-1}+L)(u^+-u^0)+Au^0-f+\xi=0,\quad \xi=\{\xi_j\}_{j=1}^J\in\partial G(u^+).
\end{equation}
For coercive $D$, the choice $R=D^{-1}$ gives exact block minimization.

\subsection{Convergence estimates}
\label{Sec:block_convergence}
By separability, the contributions of $G$ to the numerator and denominator in~\eqref{SSC_primal} reduce to Bregman distances, as shown in \cref{Cor:block}.
This corollary extends the sharp contraction estimate for the Gauss--Seidel method for linear systems in~\cite{XZ:2017}.

\begin{corollary}
\label{Cor:block}
For the block Gauss--Seidel method~\eqref{block_algorithm}, the constant $c_G$ in \cref{Thm:SSC} is given by
\begin{equation}
\label{block_quotient}
\resizebox{\linewidth}{!}{$\displaystyle
c_G=\sup_{\substack{v^0,v,v'\in\operatorname{dom}G,\\\eta\in\partial G(v)}}
\inf_{\phi\in\ker E}
\frac{\displaystyle\langle (D+L^t-R^{-1})(v-v^0),v-v'+\phi\rangle
-\frac{1}{2}\|v-v'\|_A^2-D_G(v',v;\eta)}
{\displaystyle\frac{1}{2}\|R^{-1}(v-v^0)\|_{\bar R}^2+D_G(v^0,v;\eta)}.$}
\end{equation}
Here $D_G$ is the Bregman distance in~\eqref{Bregman_G} and $D,L,R,\bar R$ are given by~\eqref{block_splitting}.
The iterates satisfy $E(u^{(n)})\to E(u)$.
If the initial sublevel set is bounded, then $E(u^{(n)})-E(u)=O(n^{-1})$.
\end{corollary}
\begin{proof}
Let $v=v^J=v^0+\undertilde w$ and $\eta=\undertilde\eta=\{\eta_j\}_{j=1}^J$.
Since $\partial G_j(w_j)=\partial G^j(v_j^J)$, we have
\begin{equation*}
(v^0,\undertilde w,\undertilde\eta)\in\widetilde{\mathcal S}
\quad\Longleftrightarrow\quad
v^0\in\operatorname{dom}G,\quad \eta\in\partial G(v).
\end{equation*}
Take any $v'\in\operatorname{dom}G$ and $\phi\in\ker E$.
By separability, the unique decomposition of $v-v'+\phi$ satisfies~\eqref{comparison_G} with equality.
Moreover, $\mathcal G$ in~\eqref{G_difference} reduces to $D_G(v'-\phi,v;\eta)$.
Hence we have
\begin{equation}
\label{block_decomposition}
\mathcal C(v^0,\undertilde w;v')=v-v'+\ker E,\quad
\{z_j\}_{j=1}^J=(R^t(D+L)-I)(v-v'+\phi),
\end{equation}
where $z_j$ is defined in~\eqref{XZ_z}.
Since $D_G(v'-\phi,v;\eta)=D_G(v',v;\eta)$ by the subgradient inequality~\eqref{subgradient} in the directions $\pm\phi$ and~\eqref{affine_shift}, \cref{Thm:SSC} gives~\eqref{block_quotient}.
Taking $v'=u'$ and $\phi=0$ in~\eqref{block_decomposition}, where $u'$ is the projection of $v$ onto $\operatorname*{arg\,min} E$, we obtain
\begin{equation*}
\sum_{j=1}^J\|z_j\|_{\bar R_j^{-1}}^2\lesssim\|v-u'\|^2=\operatorname{dist}(v,\operatorname*{arg\,min} E)^2.
\end{equation*}
The convergence estimates now follow from \cref{Thm:SSC_convergence,Thm:semidefinite}.
\end{proof}

Using the block separable structure, we show in \cref{Thm:block_comparison} that the sharp energy contraction factor is bounded above by that of the corresponding linear method.
Its assumption holds in particular if $A$ is injective by~\eqref{affine_shift}.

\begin{theorem}
\label{Thm:block_comparison}
Suppose that $\ker E=\ker A$.
Then the constant $c_G$ in \cref{Cor:block} satisfies $c_G\leq c_0$, and the block Gauss--Seidel method~\eqref{block_algorithm} satisfies
\begin{equation}
\label{block_linear_identity}
E(u^+)-E(u)\leq\frac{c_0}{1+c_0}(E(u^0)-E(u)),\quad
\frac{c_0}{1+c_0}=\|I-(R^{-1}+L)^{-1}A\|_A^2,
\end{equation}
where $D,L,R,\bar R$ are given by~\eqref{block_splitting} and
\begin{equation}
\label{block_linear_constant}
c_0=\sup_{\substack{v\in V,\\\|v\|_A=1}}\inf_{\phi\in\ker A}
\|(R^t(D+L)-I)(v+\phi)\|_{\bar R^{-1}}^2.
\end{equation}
\end{theorem}
\begin{proof}
Using~\eqref{SSC_XZ} with $B=(R^{-1}+L)^{-1}$ and the expression for $z_j$ in~\eqref{block_decomposition}, we obtain the equality in~\eqref{block_linear_identity} and the expression for $c_0$ in~\eqref{block_linear_constant}.
To prove $c_G\leq c_0$, we may assume that $c_0<\infty$.
Applying \cref{Cor:block} with $G=0$ gives, for any $v^0,v,v'\in V$,
\begin{equation}
\label{block_linear_bound}
\inf_{\phi\in\ker A}\langle (D+L^t-R^{-1})(v-v^0),v-v'+\phi\rangle
-\frac{1}{2}\|v-v'\|_A^2
\leq\frac{c_0}{2}\|R^{-1}(v-v^0)\|_{\bar R}^2.
\end{equation}
For $v^0,v'\in\operatorname{dom}G$ and $\eta\in\partial G(v)$, we may subtract $D_G(v',v;\eta)$ from the left-hand side of~\eqref{block_linear_bound} and add $c_0D_G(v^0,v;\eta)$ to the right-hand side by nonnegativity of the Bregman distances.
Since $\ker E=\ker A$, \cref{Cor:block} gives $c_G\leq c_0$.
The inequality in~\eqref{block_linear_identity} now follows from \cref{Thm:SSC}.
\end{proof}

\begin{remark}
\label[remark]{Rem:block_overlap}
The bound in \cref{Thm:block_comparison} can fail for general space decompositions, even for two blocks sharing a single coordinate.
Let $0<a<1$ and minimize $E$ successively over the blocks $\{1,2\}$ and $\{2,3\}$ with
\begin{equation*}
A=\begin{bmatrix}1&a&a^2\\a&1&a\\a^2&a&1\end{bmatrix}.
\end{equation*}
For $G=0$, the first block minimization gives the exact first coordinate $\frac{f_1-af_2}{1-a^2}$, so the second yields the solution and $c_0=0$.
For $G(v)=|v_2|$, take $f=0$ and $u^0=(-a^2,0,1)^t$.
The first block minimization leaves $u^0$ unchanged and the second gives $u^+=(-a^2,0,a^4)^t$.
Since $E(u)=E(0)=0$ and $\frac{E(u^+)}{E(u^0)}=a^4$, we have $c_G\geq \frac{a^4}{1-a^4}>c_0$.
\end{remark}

\subsection{Quadratic growth and linear convergence}
\label{Sec:block_growth}
Recall that in \cref{Lem:SSC_growth}, we showed that quadratic growth and strong convexity modulo $\ker E$ are necessary conditions for uniform contraction on a sublevel set and over all initial iterates and right-hand sides, respectively.
For the block Gauss--Seidel method, these conditions are also sufficient, as shown in \cref{Thm:block_growth}.

\begin{theorem}
\label{Thm:block_growth}
For the block Gauss--Seidel method~\eqref{block_algorithm}, let $c_{G,f}(M)$ and $c_G$ be given by~\eqref{SSC_sublevel} and \cref{Cor:block}, respectively, with $M\in(0,\infty]$.
\begin{enumerate}[(a)]
\item $c_{G,f}(M)<\infty$ if and only if the quadratic growth condition~\eqref{sublevel_growth} holds for some $C>0$.
\item $c_G<\infty$ if and only if $E$ is strongly convex modulo $\ker E$ in the sense of~\eqref{strong_modulo} for some $\mu>0$.
\end{enumerate}
\end{theorem}
\begin{proof}
By \cref{Lem:SSC_growth}, it suffices to prove the converse implications.
As in the proof of \cref{Cor:block}, take $\undertilde v=u^+-u'$ in \cref{Lem:SSC_bound}, where $u'$ is the projection of $u^+$ onto $\operatorname*{arg\,min} E$.
By~\eqref{sublevel_growth},~\eqref{block_decomposition}, and the boundedness of $R^t(D+L)-I$, we have
\begin{equation*}
\sum_{j=1}^J\|z_j\|_{\bar R_j^{-1}}^2\lesssim \|u^+-u'\|^2\lesssim E(u^+)-E(u)
\end{equation*}
whenever $E(u^0)-E(u)\leq M$.
Using this estimate in \cref{Lem:SSC_bound}, we obtain $E(u^+)-E(u)\lesssim E(u^0)-E(u^+)$, which proves (a).
By~\eqref{strong_modulo}, $E$ is strongly convex on $V/\ker E$ with modulus $\mu$, so~\eqref{sublevel_growth} holds with $M=\infty$ and $C=2\mu^{-1}$ independently of $f$.
Hence (b) follows from the same argument and~\eqref{SSC_constant_relation}.
\end{proof}

\section{The Dykstra algorithm}
\label{Sec:Dykstra}
The equivalence between alternating projection methods and successive subspace correction methods has been studied in the literature.
In~\cite{XZ:2002}, the method of alternating projections onto closed subspaces, originating with the von Neumann algorithm~\cite{vonNeumann:1950}, was shown to be equivalent to successive subspace correction for linear systems.
This equivalence was extended through convex duality in~\cite{JPX:2025} to the Dykstra algorithm~\cite{Dykstra:1983} for general closed convex sets, recovering earlier results~\cite{GM:1989,Han:1988,Tibshirani:2017}.
Convergence rates for a Dykstra-type projection algorithm under additional geometric assumptions were studied in~\cite{WP:2024}.
In this section, we combine this equivalence with the sharp contraction estimates derived in the preceding sections to obtain convergence estimates for the Dykstra algorithm.

Let $K_j$, $1\leq j\leq J$, be closed convex subsets of a Hilbert space $V$ with nonempty intersection $K=\bigcap_{j=1}^J K_j$.
Throughout this section, we identify $V$ with $V^*$.
For $f\in V$, we seek the projection
\begin{equation}
\label{Dykstra_projection}
u=\operatorname{proj}_K f.
\end{equation}
Given $\undertilde p^0\in V^J$, one iteration of the Dykstra algorithm~\cite{Dykstra:1983} for computing $u$ reads
\begin{equation}
\label{Dykstra_sweep}
\begin{aligned}
&u^0=f-\sum_{j=1}^Jp_j^0,\\
&u^j=\operatorname{proj}_{K_j}(u^{j-1}+p_j^0),\quad p_j^+=p_j^0+u^{j-1}-u^j,\quad 1\leq j\leq J,\\
&u^+=u^J=f-\sum_{j=1}^Jp_j^+.
\end{aligned}
\end{equation}
Starting from $\undertilde p^{(0)}=0$ and $u^{(0)}=f$, we apply~\eqref{Dykstra_sweep} repeatedly.

It was shown in~\cite{GM:1989,Han:1988} that the Dykstra algorithm is equivalent to the block Gauss--Seidel method with exact block minimization for the dual problem of~\eqref{Dykstra_projection}.
Following the formulation in~\cite{JPX:2025}, we write the dual problem as
\begin{equation}
\label{Dykstra_dual}
\inf_{\undertilde q\in V^J}
\left\{E_{\mathrm d}(\undertilde q):=
\frac12\left\|\sum_{j=1}^Jq_j-f\right\|^2+\sum_{j=1}^J\chi_{K_j}^*(q_j)\right\}.
\end{equation}
The infimum in~\eqref{Dykstra_dual} need not be attained.
The derivations of~\eqref{SSC_drop} and~\eqref{SSC_error_identity} with $\phi=0$ do not require the existence of a minimizer.

For any $\undertilde p^0\in\operatorname{dom}E_{\mathrm d}$,~\eqref{Dykstra_sweep} and the characterization of the projection give
\begin{equation*}
u^j=f-\sum_{i\leq j}p_i^+-\sum_{i>j}p_i^0\in\partial\chi_{K_j}^*(p_j^+),\quad 1\leq j\leq J.
\end{equation*}
These are precisely the optimality conditions for successive block minimization of~\eqref{Dykstra_dual} starting from $\undertilde p^0$.

For any $\undertilde q\in\operatorname{dom}E_{\mathrm d}$, Fenchel--Rockafellar duality~\cite{Rockafellar:1967} gives
\begin{equation}
\label{Dykstra_dual_error}
E_{\mathrm d}(\undertilde q)-\inf E_{\mathrm d}
=\frac12\left\|f-\sum_{j=1}^Jq_j-u\right\|^2+
\sum_{j=1}^J(\chi_{K_j}^*(q_j)-(u,q_j)).
\end{equation}
Moreover, $\undertilde p$ solves the dual problem~\eqref{Dykstra_dual} if and only if
\begin{equation}
\label{Dykstra_optimality}
u=f-\sum_{j=1}^Jp_j,\quad u\in\partial\chi_{K_j}^*(p_j),\quad 1\leq j\leq J.
\end{equation}

\subsection{Contraction of the dual energy}
\label{Sec:Dykstra_contraction}
In~\eqref{Dykstra_dual}, the right-hand side in the block Gauss--Seidel method is restricted to $(f,\dots,f)$.
To describe the possible updates as $f$ varies, let $\mathcal D$ consist of the triples $(v^+,\undertilde q^0,\undertilde q^+)\in V\times V^J\times V^J$ satisfying
\begin{equation}
\label{Dykstra_paths}
q_j^0\in\operatorname{dom}\chi_{K_j}^*,\quad
v^j=v^++\sum_{i=j+1}^J(q_i^+-q_i^0)\in\partial\chi_{K_j}^*(q_j^+),\quad 1\leq j\leq J.
\end{equation}
For any $f\in V$ and $\undertilde p^0\in\operatorname{dom}E_{\mathrm d}$, we have $(u^+,\undertilde p^0,\undertilde p^+)\in\mathcal D$ by~\eqref{Dykstra_sweep}.
Conversely, any triple in $\mathcal D$ is obtained from~\eqref{Dykstra_sweep} by taking $\undertilde p^0=\undertilde q^0$ and $f=v^++\sum_{j=1}^Jq_j^+$.

The following theorem gives a convergence estimate for the Dykstra algorithm in terms of a constant depending only on the sets $K_j$.

\begin{theorem}
\label{Thm:Dykstra}
Let $u^{(n)}$ be obtained by applying the Dykstra algorithm~\eqref{Dykstra_sweep}. Then
\begin{equation*}
\|u^{(n)}-u\|^2\leq\left(\frac{c_K}{1+c_K}\right)^n\|f-u\|^2,
\end{equation*}
where $u$ is given by~\eqref{Dykstra_projection} and
\begin{equation}
\label{Dykstra_constant}
c_K=\sup_{(v^+,\undertilde q^0,\undertilde q^+)\in\mathcal D}\inf_{v\in K}
\frac{\displaystyle\frac12\|v^+-v\|^2+\sum_{j=1}^J(q_j^+,v^j-v)}
{\displaystyle\frac12\|\undertilde q^+-\undertilde q^0\|^2+\sum_{j=1}^J D_{\chi_{K_j}^*}(q_j^0,q_j^+;v^j)}.
\end{equation}
Here $D_{\chi_{K_j}^*}$ is the Bregman distance in~\eqref{Bregman_G}, and $\mathcal D$ and $v^j$ are given by~\eqref{Dykstra_paths}.
\end{theorem}
\begin{proof}
We first characterize the contraction of the dual energy for arbitrary $f\in V$ and $\undertilde p^0\in\operatorname{dom}E_{\mathrm d}$.
Here all blocks of $A$ are $I$ and $R=I$ in~\eqref{block_splitting}, so that $(L\undertilde q)_j=\sum_{i<j}q_i$.
By~\eqref{Dykstra_dual_error} and~\eqref{Dykstra_paths}, we have
\begin{equation*}
E_{\mathrm d}(\undertilde p^+)-\inf E_{\mathrm d}
=\min_{v\in K}\left\{\frac12\|u^+-v\|^2+\sum_{j=1}^J(p_j^+,u^j-v)\right\},
\end{equation*}
where the minimum is attained at $v=u$ since $u^++\sum_{j=1}^Jp_j^+=f$.
By~\eqref{SSC_drop}, the denominator in~\eqref{Dykstra_constant} evaluated at $(u^+,\undertilde p^0,\undertilde p^+)$ equals $E_{\mathrm d}(\undertilde p^0)-E_{\mathrm d}(\undertilde p^+)$.
Thus, as in the proof of \cref{Thm:SSC}, we obtain
\begin{equation}
\label{Dykstra_identity}
\sup_{\substack{f\in V,\\ \undertilde p^0\in\operatorname{dom}E_{\mathrm d}}}
\frac{E_{\mathrm d}(\undertilde p^+)-\inf E_{\mathrm d}}
{E_{\mathrm d}(\undertilde p^0)-\inf E_{\mathrm d}}
=\frac{c_K}{1+c_K}.
\end{equation}
The desired estimate follows from~\eqref{Dykstra_dual_error} and~\eqref{Dykstra_identity}, since $E_{\mathrm d}(0)-\inf E_{\mathrm d}=\frac12\|f-u\|^2$.
\end{proof}

If each $K_j$ is a closed subspace, then $\chi_{K_j}^*=\chi_{K_j^\perp}$ and~\eqref{Dykstra_sweep} reduces to cyclic orthogonal projections.
In this case~\eqref{Dykstra_dual_error} is half the squared primal error.
Since $u^0$ ranges over $V$ already for $\undertilde p^0=0$,~\eqref{Dykstra_identity} gives
\begin{equation*}
\frac{c_K}{1+c_K}=\|\operatorname{proj}_{K_J}\cdots\operatorname{proj}_{K_1}-\operatorname{proj}_K\|^2.
\end{equation*}
If $\sum_{j=1}^J K_j^\perp$ is closed, we recover the Xu--Zikatanov identity for the decomposition $K^\perp=\sum_{j=1}^J K_j^\perp$~\cite{XZ:2002}.

For fixed $f$, suppose that the dual problem~\eqref{Dykstra_dual} has a solution.
By \cref{Thm:block_growth}(a), uniform contraction of the dual energy on a sublevel set is equivalent to quadratic growth there.
In \cref{Thm:Dykstra_uniform}, we characterize uniform contraction over all $f$ and all initial dual variables.

\begin{theorem}
\label{Thm:Dykstra_uniform}
The constant $c_K$ in \cref{Thm:Dykstra} is finite if and only if there exists $C>0$ such that
\begin{equation}
\label{Dykstra_bound}
\operatorname{dist}(\undertilde q,\operatorname*{arg\,min} E_{\mathrm d})
\leq C\left\|f-\sum_{j=1}^Jq_j-u\right\|,\quad
f\in V,\quad \undertilde q\in\operatorname{dom}E_{\mathrm d},
\end{equation}
where $u$ is given by~\eqref{Dykstra_projection}.
\end{theorem}
\begin{proof}
Suppose that $c_K<\infty$.
By~\eqref{Dykstra_identity}, the proof of \cref{Lem:SSC_growth}(a) applies with $\inf E_{\mathrm d}$ in place of $E(u)$ and $\beta=1$ in~\eqref{sweep_length_bound}.
In particular, the dual problem~\eqref{Dykstra_dual} admits a solution for every $f\in V$, and~\eqref{sublevel_growth} holds for $E_{\mathrm d}$ with $M=\infty$ and a constant independent of $f$.

Replacing $f$ by $u+t(f-u)$, $t>0$, leaves the projection $u$ unchanged and multiplies the dual solution set by $t$.
Applying~\eqref{sublevel_growth} to $t\undertilde q$ and dividing by $t^2$, we obtain from~\eqref{Dykstra_dual_error}
\begin{equation}
\label{Dykstra_scaling}
\operatorname{dist}(\undertilde q,\operatorname*{arg\,min} E_{\mathrm d})^2
\lesssim\frac12\left\|f-\sum_{j=1}^Jq_j-u\right\|^2
+\frac1t\sum_{j=1}^J(\chi_{K_j}^*(q_j)-(u,q_j)).
\end{equation}
We obtain~\eqref{Dykstra_bound} by letting $t\to\infty$ in~\eqref{Dykstra_scaling}.

For the converse, we first derive an estimate for any solution $\undertilde p$ of the dual problem~\eqref{Dykstra_dual}.
Taking $\phi=0$ in~\eqref{block_decomposition} yields $\{z_j\}_{j=1}^J=L(\undertilde p^+-\undertilde p)$.
Hence, by \cref{Lem:SSC_bound}, we have
\begin{equation}
\label{Dykstra_sweep_bound}
\left(E_{\mathrm d}(\undertilde p^+)-\inf E_{\mathrm d}+\frac12\|u^+-u\|^2\right)^2
\leq 2(E_{\mathrm d}(\undertilde p^0)-E_{\mathrm d}(\undertilde p^+))
\|L(\undertilde p^+-\undertilde p)\|^2.
\end{equation}
Now suppose that~\eqref{Dykstra_bound} holds, so that a dual solution exists for every $f\in V$.
Taking $\undertilde p$ to be the dual solution nearest to $\undertilde p^+$ and combining~\eqref{Dykstra_bound} and~\eqref{Dykstra_sweep_bound} with $(a+b)^2\geq4ab$, we obtain $c_K\leq C^2\|L\|^2$.
If $u^+=u$, then $\undertilde p^+$ is already a dual solution by~\eqref{Dykstra_bound}.
\end{proof}

For the half-spaces
\begin{equation}
\label{Dykstra_halfspaces}
K_j=\{v\in V:(a_j,v)\leq b_j\},\quad a_j\in V,\quad \|a_j\|=1,\quad b_j\in\mathbb R,\quad 1\leq j\leq J,
\end{equation}
condition~\eqref{Dykstra_bound} has a simple geometric interpretation.
For linearly independent normals, we further characterize the sharp contraction factor of the dual energy in terms of the Gram matrix
\begin{equation}
\label{Dykstra_Gram}
A=((a_i,a_j))_{i,j=1}^J=I+L+L^t,
\end{equation}
where $L$ is strictly lower triangular.

\begin{proposition}
\label{Prop:Dykstra_angle}
For the half-spaces~\eqref{Dykstra_halfspaces}, let $c_K$ be as in \cref{Thm:Dykstra}.
\begin{enumerate}[(a),beginpenalty=10000,midpenalty=10000]
\item We have $c_K<\infty$ if and only if there exists $z\in V$ such that $(a_j,z)=b_j$ for all $1\leq j\leq J$.
\item Suppose that $a_1,\dots,a_J$ are linearly independent and let $A$ and $L$ be given by~\eqref{Dykstra_Gram}. Then
\begin{equation}
\label{Dykstra_angle_bound}
\frac{c_K}{1+c_K}=\|I-(I+L)^{-1}A\|_A^2\leq 1-\det A.
\end{equation}
The inequality in~\eqref{Dykstra_angle_bound} is  strict if and only if $\operatorname{rank}L>1$.
\end{enumerate}
\end{proposition}
\begin{proof}
For $1\leq j\leq J$, we have $\operatorname{dom}\chi_{K_j}^*=\mathbb R_+a_j$ and $\chi_{K_j}^*(ta_j)=tb_j$ for $t\geq0$.

(a) Suppose that $c_K<\infty$.
Fix $v\in K$ and, for $t>0$, take $f=v+t\sum_{j=1}^Ja_j$ and $q_j=ta_j$.
By \cref{Thm:Dykstra_uniform} and the characterization of the projection in~\eqref{Dykstra_projection}, we have
\begin{equation*}
\operatorname{dist}(\undertilde q,\operatorname*{arg\,min} E_{\mathrm d})^2
\lesssim\|u-v\|^2\leq t\sum_{j=1}^J(a_j,u-v)\leq t\sum_{j=1}^J(b_j-(a_j,v)).
\end{equation*}
Hence, for sufficiently large $t$, the dual solution $\undertilde p$ nearest to $\undertilde q$ satisfies $\|\undertilde p-\undertilde q\|<t$.
Thus each $p_j$ is a positive multiple of $a_j$, and~\eqref{Dykstra_optimality} gives $(a_j,u)=b_j$ for all $j$.

Conversely, suppose that $(a_j,z)=b_j$ for all $j$.
For $\undertilde q\in\operatorname{dom}E_{\mathrm d}$, writing $q_j=t_ja_j$ with $t_j\geq0$, we have
\begin{equation*}
E_{\mathrm d}(\undertilde q)=\frac12\left\|\sum_{j=1}^Jt_ja_j-(f-z)\right\|^2+(f,z)-\frac12\|z\|^2.
\end{equation*}
Since $\sum_{j=1}^J\mathbb R_+a_j$ is closed, the dual problem~\eqref{Dykstra_dual} admits a solution.
By~\eqref{Dykstra_optimality}, the minimum is attained precisely when $\sum_{j=1}^Jt_ja_j=f-u$.
Expressing this equality in an orthonormal basis of $\operatorname{span}\{a_j\}_{j=1}^J$, we obtain by~\cite{Hoffman:1952}
\begin{equation*}
\operatorname{dist}(\undertilde q,\operatorname*{arg\,min} E_{\mathrm d})^2
=\inf_{\substack{s_j\geq0,\\\sum_j s_ja_j=f-u}}\sum_{j=1}^J|t_j-s_j|^2
\lesssim\left\|\sum_{j=1}^Jt_ja_j-f+u\right\|^2,
\end{equation*}
with an implicit constant independent of $f$.
Hence $c_K<\infty$ by \cref{Thm:Dykstra_uniform}.

(b) Writing $q_j=t_ja_j$, we reduce the dual problem~\eqref{Dykstra_dual} to the minimization of
\begin{equation*}
\frac12\|t\|_A^2-\sum_{j=1}^J((a_j,f)-b_j)t_j,\quad t=(t_1,\dots,t_J)^t\in\mathbb R_+^J.
\end{equation*}
Since $a_1,\dots,a_J$ are linearly independent, $A$ is positive definite and $\{(a_j,f)-b_j\}_{j=1}^J$ ranges over $\mathbb R^J$ as $f$ varies.
Thus, by~\eqref{Dykstra_identity}, $c_K$ equals the constant $c_G$ in \cref{Cor:block} with $G=\chi_{\mathbb R_+^J}$ and $R=I$.
By \cref{Thm:block_comparison}, we have $c_G\leq c_0$.
Conversely, given any $v^0,v,v'\in\mathbb R^J$ in~\eqref{block_quotient} for $G=0$, we may translate all three by the same vector into $\mathbb R_+^J$.
With $\eta=0$ in~\eqref{block_quotient} for $G=\chi_{\mathbb R_+^J}$, both Bregman distances vanish and the quotient is unchanged.
Hence $c_K=c_0$, and \cref{Thm:block_comparison} gives the equality in~\eqref{Dykstra_angle_bound} and
\begin{equation*}
c_K=\sup_{0\ne v\in\mathbb R^J}\frac{\|Lv\|^2}{\|v\|_A^2}=\lambda_{\max}(A^{-1}L^tL).
\end{equation*}
Since $A^{-1}L^tL$ is positive semidefinite in the $A$-inner product and $(I+L)^t(I+L)=A+L^tL$, we have
\begin{equation*}
1+c_K\leq\det(I+A^{-1}L^tL)=\frac{\det((I+L)^t(I+L))}{\det A}=\frac1{\det A}.
\end{equation*}
This proves~\eqref{Dykstra_angle_bound}, with strict inequality if and only if $A^{-1}L^tL$ has at least two positive eigenvalues, i.e., $\operatorname{rank}L>1$.
\end{proof}

\subsection{Sublinear convergence}
\label{Sec:Dykstra_sublinear}
In \cref{Prop:Dykstra_sublinear}, we prove convergence of the Dykstra algorithm and derive a sublinear convergence estimate in terms of the partial sums of the dual errors.

\begin{proposition}
\label{Prop:Dykstra_sublinear}
The iterates of the Dykstra algorithm~\eqref{Dykstra_sweep} satisfy
\begin{equation*}
\lim_{n\to\infty}E_{\mathrm d}(\undertilde p^{(n)})=\inf E_{\mathrm d},\quad
\lim_{n\to\infty}u^{(n)}=u.
\end{equation*}
Suppose that there exists $C\geq0$ such that
\begin{equation}
\label{Dykstra_partial_sums}
\inf_{\undertilde p\in\operatorname*{arg\,min} E_{\mathrm d}}
\sum_{j=1}^J\left\|\sum_{i<j}(p_i^{(k)}-p_i)\right\|^2\leq C,\quad k\geq1.
\end{equation}
Then, for $n\geq1$, we have
\begin{equation}
\label{Dykstra_rate}
\frac12\|u^{(n)}-u\|^2
\leq E_{\mathrm d}(\undertilde p^{(n)})-\inf E_{\mathrm d}
\leq\frac{\displaystyle \|f-u\|^2+2C\left(n+\sum_{k=1}^n\frac1k\right)}
{\displaystyle(n+1)(n+2)}.
\end{equation}
\end{proposition}
\begin{proof}
By~\eqref{Dykstra_dual_error}, it suffices to prove the assertions on the dual energy.
Recall from the proof of \cref{Thm:Dykstra} that $(L\undertilde q)_j=\sum_{i<j}q_i$.
Take any $\undertilde q\in\operatorname{dom}E_{\mathrm d}$.
By~\eqref{SSC_drop}, the dual energy is nonincreasing and $\sum_{n=1}^\infty\|\undertilde p^{(n)}-\undertilde p^{(n-1)}\|^2<\infty$.
As in the proof of \cref{Thm:SSC_convergence}(b), we obtain
\begin{equation*}
\|\undertilde p^{(n)}-\undertilde q\|^2=O(n),\quad
\liminf_{n\to\infty}n\|\undertilde p^{(n)}-\undertilde p^{(n-1)}\|^2=0.
\end{equation*}
By~\eqref{SSC_error_identity} in the proof of \cref{Lem:SSC_bound} and~\eqref{block_decomposition} with $\phi=0$, we have
\begin{equation*}
E_{\mathrm d}(\undertilde p^{(n)})-E_{\mathrm d}(\undertilde q)
\leq(\undertilde p^{(n)}-\undertilde p^{(n-1)},L(\undertilde p^{(n)}-\undertilde q)).
\end{equation*}
By the Cauchy--Schwarz inequality, the right-hand side tends to zero along a subsequence.
By monotonicity, $\lim_{n\to\infty}E_{\mathrm d}(\undertilde p^{(n)})\leq E_{\mathrm d}(\undertilde q)$.
Since $\undertilde q$ is arbitrary, we obtain the first assertion.

Now suppose that~\eqref{Dykstra_partial_sums} holds, so that the dual problem~\eqref{Dykstra_dual} has a solution.
Taking the infimum over all dual solutions in~\eqref{Dykstra_sweep_bound} and using~\eqref{Dykstra_partial_sums}, we obtain
\begin{equation*}
(E_{\mathrm d}(\undertilde p^{(k)})-\inf E_{\mathrm d})^2
\leq 2C(E_{\mathrm d}(\undertilde p^{(k-1)})-E_{\mathrm d}(\undertilde p^{(k)})),\quad k\geq1.
\end{equation*}
This is~\eqref{semidefinite_recurrence} for the dual energy.
Proceeding as in the proof of \cref{Thm:semidefinite}, we obtain~\eqref{Dykstra_rate} since $2(E_{\mathrm d}(0)-\inf E_{\mathrm d})=\|f-u\|^2$ by~\eqref{Dykstra_dual_error}.
\end{proof}

For $J\geq2$, suppose that $M=\max_{i<J}\sup_{k\geq0}\|p_i^{(k)}-p_i\|<\infty$ for some solution $\undertilde p$ of the dual problem~\eqref{Dykstra_dual}.
Then~\eqref{Dykstra_partial_sums} holds with $C=M^2\sum_{i=1}^{J-1}i^2$.
Thus the leading constant $2C$ in~\eqref{Dykstra_rate} is at most $2(J-1)^3M^2$, whereas the corresponding constant in the $O(n^{-1})$ estimate for alternating minimization in~\cite{Pang:2016} is at least $3(J-1)^3M^2$.

\section{Multigrid methods for variational inequalities}
\label{Sec:Obstacle}
In this section, we consider multigrid methods for variational inequalities arising from~\eqref{model} when $G$ is the indicator of a closed convex set.
Such methods have been studied extensively for obstacle problems~\cite{GK:2009,Mandel:1984}.
We compare three ways of imposing the constraints locally, namely, exact local problems~\cite{Badea:2006,BTW:2003,Park:2024VI}, monotone multigrid~\cite{Kornhuber:1994,Kornhuber:1996}, and constraint decomposition~\cite{BF:2024,Tai:2003}.
Combining the results of \cref{Sec:SSC} with multilevel estimates, we derive sharp estimates for the energy contraction factors of these methods.
Finally, we extend the upper bound for exact local problems to semilinear elliptic problems.

Let $\Omega\subset\mathbb R^d$, $d=2,3$, be a bounded polyhedral domain.
Let $\mathcal T_1,\dots,\mathcal T_L$ be nested, quasi-uniform, shape-regular simplicial meshes obtained by uniform refinement of a fixed initial mesh.
For $1\leq j\leq L$, let $h_j$ be the mesh size of $\mathcal T_j$ and let $V_{h_j}\subset H_0^1(\Omega)$ be the corresponding continuous piecewise linear finite element space.
We assume that $h_j\simeq2^{1-j}$ and set $h=h_L$.

For $\underline{\psi},\overline{\psi}\in V_h$, let
\begin{equation*}
K_h=\{v\in V_h:\underline{\psi}\leq v\leq\overline{\psi}\text{ in }\Omega\}.
\end{equation*}
Since functions in $V_h$ are piecewise linear and vanish on $\partial\Omega$, the bounds on $v$ need only be imposed at the interior vertices of $\mathcal T_L$.
We assume that $\underline{\psi}<\overline{\psi}$ at these vertices.
For a unilateral obstacle, we omit the upper bound.

For $f\in V_h^*$, the obstacle problem is to find $u\in K_h$ such that
\begin{equation*}
\int_\Omega\nabla u\cdot\nabla(v-u)\,dx\geq\langle f,v-u\rangle,\quad v\in K_h.
\end{equation*}
This variational inequality is equivalent to the constrained quadratic optimization problem
\begin{equation}
\label{obstacle_FE}
\min_{v\in K_h}\left\{\frac12\int_\Omega|\nabla v|^2\,dx-\langle f,v\rangle\right\}.
\end{equation}
Indeed, with $V=V_h$, $G=\chi_{K_h}$, and $A\colon V_h\to V_h^*$ given by
\begin{equation*}
\langle Av,w\rangle=\int_\Omega\nabla v\cdot\nabla w\,dx,\quad v,w\in V_h,
\end{equation*}
the variational inequality is precisely the optimality condition~\eqref{optimality} for~\eqref{obstacle_FE}.
Since $A$ is coercive, $\ker E=\{0\}$ by~\eqref{affine_shift}.

Let $\{x_{j,k}\}_{k=1}^{N_j}$ be the interior vertices of $\mathcal T_j$ and let $\{\phi_{j,k}\}_{k=1}^{N_j}$ be the corresponding nodal basis of $V_{h_j}$.
We consider the multilevel space decomposition
\begin{equation}
\label{multilevel_decomposition}
V_h=\sum_{j=1}^L\sum_{k=1}^{N_j} V_{j,k},\quad
V_{j,k}=\operatorname{span}\{\phi_{j,k}\},\quad
\omega_{j,k}=\operatorname{supp}\phi_{j,k}.
\end{equation}
For $w_{j,k}\in V_{j,k}$, we have $\operatorname{supp}w_{j,k}\subseteq\omega_{j,k}$ and, by scaling~(see, e.g.,~\cite{TW:2005}),
\begin{equation}
\label{nodal_scaling}
\|w_{j,k}\|_{L^{\infty}(\omega_{j,k})}
=|w_{j,k}(x_{j,k})|\simeq h_j^{1-\frac{d}{2}}\|w_{j,k}\|_A.
\end{equation}

In \cref{Alg:SSC}, we take the inclusions $\Pi_{j,k}\colon V_{j,k}\to V_h$ and $R_{j,k}=A_{j,k}^{-1}$.
We visit the levels from $L$ to $1$ and number the vertices on each level in the order of the corrections.
The total number of corrections is $J=\sum_{j=1}^L N_j$.
For $(v^0,\undertilde w)\in\mathcal S$, let $v^{j,0}$ denote the iterate at the start of level $j$ and set $v^{j,k}=v^{j,k-1}+w_{j,k}$.
Thus $v^{L,0}=v^0$, $v^{j-1,0}=v^{j,N_j}$ for $j>1$, and $v^{1,N_1}=v^J$. We use the same indexing for the iterates $u^{j,k}$ of \cref{Alg:SSC}.

The strengthened Cauchy--Schwarz inequality~\eqref{space_interaction} holds with $\gamma\lesssim1$ for the decomposition~\eqref{multilevel_decomposition} (see~\cite{TW:2005,Xu:1992}).
In particular,
\begin{equation}
\label{path_sum_norm}
\left\|\sum_{j=1}^L\sum_{k=1}^{N_j}v_{j,k}\right\|_A^2
\lesssim\sum_{j=1}^L\sum_{k=1}^{N_j}\|v_{j,k}\|_A^2,\quad v_{j,k}\in V_{j,k}.
\end{equation}

\subsection{Exact local problems}
\label{Sec:exact_local}
At the current iterate $v\in K_h$, the exact local functional in~\eqref{local_minimization} is given by
\begin{equation*}
K_{j,k}=\{z\in V_{j,k}:v+z\in K_h\},\quad G_{j,k}=\chi_{K_{j,k}}.
\end{equation*}
Thus the local problem on $V_{j,k}$ reads
\begin{equation}
\label{obstacle_exact_local}
w_{j,k}=\operatorname*{arg\,min}_{\substack{z\in V_{j,k},\\v+z\in K_h}}
\left\{\langle F'(v),z\rangle+\frac12\|z\|_A^2\right\}.
\end{equation}
In the nonlinear Gauss--Seidel method proposed in~\cite{BTW:2003}, one minimizes the energy successively along the coarse basis functions.
The fine vertices in the support of each basis function determine the feasible interval.
Alternatively, one may apply forward--backward splitting to the dual of the coarse problem as in~\cite{Park:2024VI}, with a multiplier for each fine-grid inequality.
In either approach, the constraints require fine-grid computations even on a coarse space.

For the exact local problems~\eqref{obstacle_exact_local}, a direct search for the endpoints of the feasible intervals visits $O(N_L)$ fine vertices per level, counting multiplicities.
Thus a direct implementation requires $O(N_L\log N_L)$ operations per sweep.
This motivates the use of inexact local problems for which the cost of a sweep is $O(N_L)$.

\subsection{Monotone multigrid method}
\label{Sec:monotone}
The monotone multigrid method~\cite{Kornhuber:1994,Mandel:1984} can be written as the successive subspace correction method for the decomposition~\eqref{multilevel_decomposition} with the following inexact local problems.
For $1\leq j\leq L$ and $1\leq k\leq N_j$, we denote the bounds on $w_{j,k}(x_{j,k})$ by $\underline{d}_{j,k}$ and $\overline{d}_{j,k}$.
Given $u^0\in K_h$, we first set
\begin{equation*}
\underline{d}_{L,k}=\underline{\psi}(x_{L,k})-u^0(x_{L,k}),\quad
\overline{d}_{L,k}=\overline{\psi}(x_{L,k})-u^0(x_{L,k}),\quad 1\leq k\leq N_L.
\end{equation*}
For a unilateral obstacle, $\overline{d}_{L,k}=\infty$.

Once the bounds on level $j$ are given, we take
\begin{equation*}
K_{j,k}=\{t\phi_{j,k}:\underline{d}_{j,k}\leq t\leq\overline{d}_{j,k}\},\quad
G_{j,k}=\chi_{K_{j,k}}.
\end{equation*}
Then~\eqref{local_problem} reads
\begin{equation}
\label{defect_model}
w_{j,k}=\operatorname{proj}_{[\underline{d}_{j,k},\overline{d}_{j,k}]}
\left(\frac{\langle f-Au^{j,k-1},\phi_{j,k}\rangle}{\|\phi_{j,k}\|_A^2}\right)\phi_{j,k}.
\end{equation}
For $j=L,\dots,2$, we update the bounds after the corrections on level $j$ and restrict them to level $j-1$ by
\begin{equation}
\label{defect_transfer}
\underline{d}_{j-1,k}=\max_{i:\phi_{j-1,k}(x_{j,i})>0}
\{\underline{d}_{j,i}-w_{j,i}(x_{j,i})\},\quad
\overline{d}_{j-1,k}=\min_{i:\phi_{j-1,k}(x_{j,i})>0}
\{\overline{d}_{j,i}-w_{j,i}(x_{j,i})\}.
\end{equation}

By construction, $\underline{d}_{j,k}\leq0\leq\overline{d}_{j,k}$ on every level.
For any $z_{j-1,k}\in K_{j-1,k}$, $1\leq k\leq N_{j-1}$, we obtain from~\eqref{defect_transfer}
\begin{equation}
\label{defect_feasibility}
\underline{d}_{j,i}\leq w_{j,i}(x_{j,i})+\sum_{k=1}^{N_{j-1}}z_{j-1,k}(x_{j,i})\leq\overline{d}_{j,i},\quad 1\leq i\leq N_j,
\end{equation}
since the basis functions are nonnegative and sum to at most one.
For any $(v^0,\undertilde w)\in\mathcal S$, iterating~\eqref{defect_feasibility} up to level $L$ with the remaining corrections set to zero gives $v^{j,k-1}+K_{j,k}\subseteq K_h$.
Hence~\eqref{local_majorization} holds and \cref{Thm:SSC} applies.
The sets $K_{j,k}$ are fixed within each level but depend on the corrections on finer levels through~\eqref{defect_transfer}.

We restrict the residual by the transpose of interpolation and update it on the current level after each correction.
The corrections are accumulated on their respective levels and prolonged at the end of the sweep.
Since only adjacent levels are involved, the total cost is $O(\sum_{j=1}^L N_j)=O(N_L)$.

Global convergence of the monotone multigrid method and its asymptotic rate in two dimensions are discussed in~\cite{GK:2009}.
For bilateral obstacles, the energy contraction factor of the monotone multigrid method in~\cite{Badea:2014} is bounded by $1-\frac{1}{1+C}$.
Under uniform refinement, the estimate for $C$ is of order $L^3$ in two dimensions and $Lh^{-1}$ in three dimensions.

In \cref{Thm:bilateral_sharp}, we apply \cref{Prop:path_estimate,Prop:SSC_necessary} to obtain sharper upper bounds and matching lower bounds for the exact local problems~\eqref{obstacle_exact_local} and the monotone multigrid method~\eqref{defect_model}.

\begin{theorem}
\label{Thm:bilateral_sharp}
For the obstacle problem~\eqref{obstacle_FE}, consider \cref{Alg:SSC} with the decomposition~\eqref{multilevel_decomposition}, $R_{j,k}=A_{j,k}^{-1}$, and either the exact local problems~\eqref{obstacle_exact_local} or the monotone multigrid corrections~\eqref{defect_model}.
Let $c_G$ be as in \cref{Thm:SSC} and let $\tau_0$ be defined as in~\eqref{path_decomposition} with~\eqref{path_G} replaced by~\eqref{path_feasible}.
For all sufficiently small $h$, we have
\begin{equation}
\label{bilateral_sharp}
c_G\simeq\tau_0^{-1}\simeq C_{d,h},\quad\text{where}\quad C_{d,h}=
\begin{cases}
L^2,&d=2,\\
h^{-\frac{2}{3}},&d=3.
\end{cases}
\end{equation}
The implicit constants are independent of the obstacles and the ordering within each level.
\end{theorem}

By \cref{Thm:SSC}, the upper bound in \cref{Thm:bilateral_sharp} gives a global linear convergence rate without any assumption on the active set.

The following two lemmas on the multilevel decomposition~\eqref{multilevel_decomposition} are proved in \cref{App:multilevel}.
The first lemma gives a stable multilevel decomposition of any $v\in V_h$.
At each fine vertex $x$, the partial sums from coarse to fine vary monotonically from zero to $v(x)$.

\begin{lemma}
\label{Lem:monotone}
Let $v\in V_h$ and, for $1\leq j\leq L$ and $1\leq k\leq N_j$, let $w_{j,k}\in V_{j,k}$ and $\rho_{j,k}\geq0$.
Suppose that $\rho_{L,k}=0$ for $1\leq k\leq N_L$ and that
\begin{equation}
\label{local_rho}
\rho_{j,k}\lesssim\sum_{m=j}^L
\max_{i:\omega_{m,i}\cap\omega_{j,k}\ne\emptyset}\|w_{m,i}\|_{L^{\infty}(\omega_{m,i})}.
\end{equation}
Then $v$ admits a decomposition $v=\sum_{j=1}^L\sum_{k=1}^{N_j}v_{j,k}$, $v_{j,k}\in V_{j,k}$, with the following properties.
At every fine vertex $x$ with $\phi_{j,k}(x)>0$, we have $v_{j,k}(x)v(x)\geq0$ and
\begin{equation}
\label{pointwise_separation}
\max\left\{|v_{j,k}(x_{j,k})|,\sum_{m=1}^j\sum_{i=1}^{N_m}|v_{m,i}(x)|\right\}
\leq\max\{|v(x)|-\rho_{j,k},0\}.
\end{equation}
Moreover,
\begin{equation}
\label{multilevel_cost}
\sum_{j=1}^L\sum_{k=1}^{N_j}\|v_{j,k}\|_A^2
\lesssim C_{d,h}\left(\|v\|_A^2+\sum_{j=1}^L\sum_{k=1}^{N_j}\|w_{j,k}\|_A^2\right),
\end{equation}
where $C_{d,h}$ is defined in~\eqref{bilateral_sharp}.
\end{lemma}

Consider the subspace of $V_h$ consisting of functions that vanish at a prescribed set of fine vertices.
This subspace is the sum of the nodal subspaces $V_{j,k}$ contained in it.
The next lemma shows that we can choose the vertices and a nonzero function $w$ in this subspace so that the strengthened Cauchy--Schwarz constants between $\operatorname{span}\{w\}$ and all such $V_{j,k}$ are simultaneously small.

\begin{lemma}
\label{Lem:restricted}
For all sufficiently small $h$, there exists a set $\mathcal A$ of interior fine vertices such that the space
\begin{equation*}
V_{h,\mathcal A}=\{v\in V_h:v(x)=0\text{ for all }x\in\mathcal A\}
\end{equation*}
contains a nonzero function $w$ satisfying
\begin{equation}
\label{active_lower_test}
\sum_{j=1}^L\sum_{\substack{1\leq k\leq N_j,\\\phi_{j,k}\in V_{h,\mathcal A}}}
\frac{\langle Aw,\phi_{j,k}\rangle^2}{\|\phi_{j,k}\|_A^2}
\lesssim C_{d,h}^{-1}\|w\|_A^2,
\end{equation}
where $C_{d,h}$ is defined in~\eqref{bilateral_sharp}.
\end{lemma}

We now apply \cref{Prop:path_estimate} to the decomposition in \cref{Lem:monotone} and \cref{Prop:SSC_necessary} to the subspace in \cref{Lem:restricted} to prove \cref{Thm:bilateral_sharp}.

\begin{proof}[Proof of \cref{Thm:bilateral_sharp}]
We first show that $\tau_0\gtrsim C_{d,h}^{-1}$.
Take any $(v^0,\undertilde w)\in\mathcal S$ and $v\in K_h$.
Set $\rho_{L,k}=0$ and
\begin{equation}
\label{obstacle_rho}
\rho_{j,k}=(d+1)\sum_{m=j}^L
\max_{i:\omega_{m,i}\cap\omega_{j,k}\ne\emptyset}\|w_{m,i}\|_{L^{\infty}(\omega_{m,i})},
\quad 1\leq j<L.
\end{equation}
Using \cref{Lem:monotone}, we decompose $v^0-v$ and define $v_{j,k}$ by
\begin{equation}
\label{coarse_add}
v^0-v=\sum_{j=1}^L\sum_{k=1}^{N_j}a_{j,k},\quad a_{j,k}\in V_{j,k},\quad
v_{j,k}=w_{j,k}+a_{j,k}.
\end{equation}
Then~\eqref{comparison_sum} holds with $\phi=0$, and~\eqref{path_cost} follows from~\eqref{multilevel_cost} for $\tau$ a sufficiently small positive multiple of $C_{d,h}^{-1}$.

We verify~\eqref{path_feasible} at $\tau=1$ for both methods.
For any fine vertex $x$ with $\phi_{j,k}(x)>0$, we have
\begin{equation}
\label{obstacle_shift}
|v^{j,k-1}(x)-v^0(x)|\leq\rho_{j,k}.
\end{equation}
Indeed, at most $d+1$ basis functions per level are positive at $x$, and for $j=L$ all preceding corrections vanish at $x=x_{L,k}$.

Suppose that $a_{j,k}(x_{j,k})>0$.
At every fine vertex $x$ with $\phi_{j,k}(x)>0$, \cref{Lem:monotone} gives
\begin{equation}
\label{obstacle_slack}
0<a_{j,k}(x_{j,k})\leq v^0(x)-v(x)-\rho_{j,k}
\leq v^0(x)-\underline{\psi}(x)-\rho_{j,k}.
\end{equation}
For the exact local problems~\eqref{obstacle_exact_local},~\eqref{obstacle_shift} and~\eqref{obstacle_slack} give $v^{j,k-1}(x)-a_{j,k}(x)\geq\underline{\psi}(x)$.
For the monotone multigrid method~\eqref{defect_model}, expanding the maxima in~\eqref{defect_transfer} gives
\begin{equation*}
-\underline{d}_{j,k}\geq
\min_{i:\phi_{j,k}(x_{L,i})>0}
\{v^0(x_{L,i})-\underline{\psi}(x_{L,i})\}-\rho_{j,k}.
\end{equation*}
Indeed, each chain of vertices in~\eqref{defect_transfer} stays where $\phi_{j,k}>0$ by nestedness and nonnegative interpolation.
By~\eqref{obstacle_rho}, the sum of the absolute values of the nodal corrections along the chain is at most $\rho_{j,k}$.
It follows from~\eqref{obstacle_slack} that $-a_{j,k}(x_{j,k})\geq\underline d_{j,k}$.
For a negative coefficient the same argument applies to the upper obstacle, if present.
Thus $w_{j,k}-v_{j,k}=-a_{j,k}\in K_{j,k}$ in both methods, and~\eqref{path_feasible} holds for every $0\leq\tau\leq1$ by convexity.
Hence $c_G\lesssim\tau_0^{-1}\lesssim C_{d,h}$ by \cref{Prop:path_estimate}.

For the lower bound, take $\mathcal A$ and $w$ from \cref{Lem:restricted}.
In \cref{Prop:SSC_necessary}, choose $p\in V_h^*$ by
\begin{equation*}
\langle p,v\rangle=-\sum_{x\in\mathcal A}v(x).
\end{equation*}
Then $K_p$ consists of the functions in $K_h$ that agree with $\underline{\psi}$ on $\mathcal A$.
Since the remaining nodal values can vary independently, $W_p$ in~\eqref{restricted_space} equals $V_{h,\mathcal A}$.
As each $V_{j,k}$ is one-dimensional, the sum in \cref{Rem:restricted_projection} equals the left-hand side of~\eqref{active_lower_test}.
Thus \cref{Prop:SSC_necessary,Lem:restricted} give
\begin{equation}
\label{obstacle_lower}
C_{d,h}\lesssim(\sqrt{1+c_G}+\sqrt{c_G})^2\lesssim1+c_G.
\end{equation}
Since $C_{d,h}\to\infty$ as $h\to0$,~\eqref{obstacle_lower} gives $C_{d,h}\lesssim c_G\lesssim\tau_0^{-1}$.
\end{proof}

\subsection{Constraint decomposition methods}
\label{Sec:constraint_decomposition}
The bounds in~\eqref{defect_transfer} depend on the corrections on the finer levels.
In a constraint decomposition method~\cite{Park:2020,Tai:2003}, the local constraint sets depend only on the initial iterate $v^0$.
Given $v^0\in K_h$, suppose that the closed convex sets $K_{j,k}(v^0)\subset V_{j,k}$ satisfy
\begin{equation}
\label{full_CD}
0\in K_{j,k}(v^0),\quad \sum_{j=1}^L\sum_{k=1}^{N_j} K_{j,k}(v^0)\subseteq K_h-v^0.
\end{equation}
Setting all later corrections to zero gives $v^{j,k-1}+K_{j,k}(v^0)\subseteq K_h$.
Thus the local problems with $G_{j,k}=\chi_{K_{j,k}(v^0)}$ satisfy~\eqref{local_majorization} and \cref{Ass:local}.

For both unilateral and bilateral obstacles, the differences of the restricted bounds on consecutive levels in the downward step of~\cite{BF:2024} yield local constraints satisfying~\eqref{full_CD}.
By \cref{Prop:path_estimate,Prop:fixed_constraints}, we can estimate $c_G$ from above and below using the same $\tau_0$ in~\eqref{fixed_decomposition}.
We illustrate this for the unilateral constraint decomposition in~\cite{Tai:2003}.

For $v\in K_h$, set $s_L(v)=v-\underline{\psi}$ and $s_0(v)=0$.
For $1\leq j<L$, define $s_j(v)\in V_{h_j}$ by
\begin{equation}
\label{slack_min}
s_j(v)(x_{j,k})=\min_{x\in\omega_{j,k}}\{v(x)-\underline{\psi}(x)\},\quad 1\leq k\leq N_j.
\end{equation}
We take
\begin{equation}
\label{Tai_constraints}
K_{j,k}(v^0)=\{t\phi_{j,k}:t\geq(s_{j-1}(v^0)-s_j(v^0))(x_{j,k})\}.
\end{equation}
By nestedness, the support of $\phi_{j,k}$ is contained in that of each basis function on level $j-1$ positive at $x_{j,k}$. Hence $s_{j-1}(v)\leq s_j(v)$.
The lower bounds in~\eqref{Tai_constraints} sum, after nodal interpolation, to $\underline{\psi}-v^0$. Since the finest basis functions generate the nonnegative cone in $V_h$, the inclusion in~\eqref{full_CD} is an equality.

In \cref{Thm:Tai}, we derive a sharp estimate for the convergence rate of the constraint decomposition method.

\begin{theorem}
\label{Thm:Tai}
For the unilateral obstacle problem~\eqref{obstacle_FE}, consider \cref{Alg:SSC} with the decomposition~\eqref{multilevel_decomposition}, $R_{j,k}=A_{j,k}^{-1}$, and the local constraints~\eqref{Tai_constraints}.
Let $c_G$ and $\tau_0$ be as in \cref{Prop:fixed_constraints}.
For all sufficiently small $h$, we have
\begin{equation*}
c_G\simeq\tau_0^{-1}\simeq
\begin{cases}
L^2,&d=2,\\
h^{-1},&d=3.
\end{cases}
\end{equation*}
The implicit constants are independent of the obstacle and the ordering within each level.
\end{theorem}
\begin{proof}
We first prove the upper bounds.
Take any $v^0,v\in K_h$ and set $e=v^0-v$, $e_j=s_j(v^0)-s_j(v)$, and
\begin{equation*}
v_{j,k}=(e_j-e_{j-1})(x_{j,k})\phi_{j,k}.
\end{equation*}
Then $\sum_{j=1}^L\sum_{k=1}^{N_j}v_{j,k}=e_L=e$ and $-v_{j,k}\in K_{j,k}(v^0)$ since $s_{j-1}(v)\leq s_j(v)$.

For $j>1$, let $\omega$ be the union of the vertex patches of an element of $\mathcal T_{j-1}$ containing $x_{j,k}$.
By~\eqref{slack_min} and $e=0$ on $\partial\Omega$, both $e_j(x_{j,k})$ and $e_{j-1}(x_{j,k})$ lie between the minimum and maximum of $e$ on $\omega$.
Thus
\begin{equation*}
|(e_j-e_{j-1})(x_{j,k})|\leq 2\|e-e(x_{j,k})\|_{L^\infty(\omega)}.
\end{equation*}
Let $c_d(t)$, $t\geq1$, denote the mesh-dependent factor in the discrete Sobolev inequality~\eqref{patch_sobolev}, namely,
\begin{equation}
\label{c_d}
c_2(t)=\sqrt{1+\log t},
\qquad
c_3(t)=\sqrt{t}.
\end{equation}
By~\eqref{nodal_scaling}, the discrete Sobolev inequality~\eqref{patch_sobolev}, and bounded overlap on each level, we have
\begin{equation}
\label{Tai_cost}
\sum_{j=1}^L\sum_{k=1}^{N_j}\|v_{j,k}\|_A^2
\lesssim\sum_{j=1}^L c_d\left(\frac{h_j}{h}\right)^2\|e\|_A^2
\lesssim\begin{cases}L^2\|e\|_A^2,&d=2,\\ h^{-1}\|e\|_A^2,&d=3.\end{cases}
\end{equation}
On the fixed coarsest grid, we used $|e_1(x_{1,k})|\leq\|e\|_{L^\infty(\Omega)}$ and the discrete Sobolev inequality on the elements of $\mathcal T_1$ together with the Poincar\'e inequality.
Hence~\eqref{fixed_decomposition} follows from~\eqref{Tai_cost} for $\tau$ a sufficiently small positive multiple of $L^{-2}$ or $h$, respectively, and \cref{Prop:path_estimate} gives the upper bounds.

For $d=2$, the argument leading to~\eqref{obstacle_lower} in the proof of \cref{Thm:bilateral_sharp} gives $L^2\lesssim c_G\lesssim\tau_0^{-1}$.

For $d=3$, by \cref{Prop:fixed_constraints}, it suffices to show that $\tau_0\lesssim h$.
Fix a level $m$ and a vertex $x_*$ whose level-$m$ patch is contained in $\Omega$. Write $x_*=x_{L,k}$.
Choose $v^0$ so that $s_L(v^0)=1$ at all interior fine vertices and take $v=v^0-\phi_{L,k}\in K_h$.
Since $s_L(v^0)=1$ on the level-$m$ patch, we have $s_{j-1}(v^0)(x_*)=s_j(v^0)(x_*)=1$ for $j>m$.
Take a decomposition~\eqref{fixed_decomposition} of $v^0-v=\phi_{L,k}$ with $\tau=\tau_0$.
Then $v_{j,i}(x_*)\leq0$ for $j>m$ by~\eqref{Tai_constraints}.
Since $m$ is fixed,~\eqref{fixed_decomposition} and~\eqref{nodal_scaling} give
\begin{equation*}
1\leq\left(\sum_{j=1}^m\sum_{i=1}^{N_j}v_{j,i}(x_*)\right)^2
\lesssim\sum_{j=1}^m\sum_{i=1}^{N_j}\|v_{j,i}\|_A^2
\leq\tau_0^{-1}\|\phi_{L,k}\|_A^2\simeq\tau_0^{-1}h.
\end{equation*}
This proves the desired bound.
\end{proof}

In three dimensions, \cref{Thm:bilateral_sharp,Thm:Tai} show that $c_G$ is of order $h^{-\frac{2}{3}}$ for monotone multigrid and $h^{-1}$ for the constraint decomposition~\eqref{Tai_constraints}.

\subsection{Extension to semilinear elliptic problems}
\label{Sec:pointwise}
We now consider~\eqref{model} with $V=H_0^1(\Omega)$, $f\in H^{-1}(\Omega)$, and
\begin{equation}
\label{pointwise_integral}
\langle Av,w\rangle=\int_\Omega\nabla v\cdot\nabla w\,dx,
\quad G(v)=\int_\Omega g(x,v(x))\,dx.
\end{equation}
Here $g\colon\bar\Omega\times\mathbb R\to\mathbb R$ is continuous and convex in its second argument.
Examples include semilinear elliptic problems~\cite{Park:2024} and $L^1$ penalty methods for obstacle problems~\cite{TSFO:2015}.

Let $I_h$ denote nodal interpolation at all vertices of $\mathcal T_L$.
Following~\cite{Park:2024}, we apply the trapezoidal rule on each simplex to the integral defining $G$ in~\eqref{pointwise_integral}.
For $v\in V_h$, this amounts to replacing $G(v)$ by $\int_\Omega I_h[g(\cdot,v(\cdot))]\,dx$.
Omitting the constant contribution from the boundary vertices, we obtain
\begin{equation}
\label{pointwise_G}
G_h(v)=\sum_{i=1}^{N_L}g_i(v(x_{L,i})),
\quad g_i(t)=g(x_{L,i},t)\int_\Omega\phi_{L,i}\,dx.
\end{equation}
We minimize $E_h=F+G_h$ on $V_h$, writing $A$ and $f$ also for the discrete operator and right-hand side, respectively.
For the analysis, we allow arbitrary proper, lower semicontinuous, and convex functions $g_i\colon\mathbb R\to\overline{\mathbb R}$ in~\eqref{pointwise_G}.
In particular, taking $g_i=\chi_{[\underline{\psi}(x_{L,i}),\overline{\psi}(x_{L,i})]}$ gives~\eqref{obstacle_FE}.

At the current iterate $v\in\operatorname{dom}G_h$, the exact local functionals are given by
\begin{equation*}
G_{j,k}(z)=G_h(v+z)-G_h(v),\quad z\in V_{j,k}.
\end{equation*}
The following result extends the upper bound in \cref{Thm:bilateral_sharp} to~\eqref{pointwise_G}.

\begin{theorem}
\label{Thm:pointwise}
For the discrete problem with $G=G_h$ given by~\eqref{pointwise_G}, consider \cref{Alg:SSC} with the decomposition~\eqref{multilevel_decomposition}, $R_{j,k}=A_{j,k}^{-1}$, and exact local problems.
Let $c_{G_h}$ be as in \cref{Thm:SSC} and let $\tau_0$ be defined by~\eqref{path_decomposition}.
Then
\begin{equation*}
c_{G_h}\lesssim\tau_0^{-1}\lesssim C_{d,h}
\end{equation*}
uniformly in the proper, lower semicontinuous, and convex functions $g_i$, where $C_{d,h}$ is defined in~\eqref{bilateral_sharp}.
\end{theorem}
\begin{proof}
Take any $(v^0,\undertilde w)\in\mathcal S$ and $v\in\operatorname{dom}G_h$.
We use the decomposition~\eqref{coarse_add} in the proof of \cref{Thm:bilateral_sharp}.
Since~\eqref{path_cost} holds for $\tau$ a sufficiently small positive multiple of $C_{d,h}^{-1}$, it suffices by \cref{Prop:path_estimate} to verify~\eqref{path_exact} with $\phi=0$.

Starting from $v$, add the $a_{j,k}$ from coarse to fine and let $s$ denote the partial sum just before adding $a_{j,k}$.
By \cref{Lem:monotone}, the partial sums vary monotonically from $v$ to $v^0$ at every fine vertex and hence belong to $\operatorname{dom}G_h$.
At each fine vertex $x$ with $a_{j,k}(x)\ne0$, we have by~\eqref{pointwise_separation} and~\eqref{obstacle_shift}
\begin{equation}
\label{pointwise_order}
|v^{j,k-1}(x)-v^0(x)|\leq\rho_{j,k}\leq|v^0(x)-s(x)-a_{j,k}(x)|.
\end{equation}
By~\eqref{pointwise_order}, both $s+a_{j,k}$ and $v^{j,k-1}-a_{j,k}$ lie between $s$ and $v^{j,k-1}$ at every fine vertex.
Since their sum is unchanged,~\eqref{pointwise_G} and the convexity of each $g_i$ give
\begin{equation}
\label{pointwise_local_bound}
G_{j,k}(w_{j,k}-v_{j,k})=G_h(v^{j,k-1}-a_{j,k})-G_h(v^{j,k-1})
\leq G_h(s)-G_h(s+a_{j,k}).
\end{equation}
Summing~\eqref{pointwise_local_bound} from coarse to fine, we obtain~\eqref{path_exact}.
\end{proof}

The monotonicity in the proof of \cref{Thm:pointwise} can fail inside an element.
As the following example shows, exact integration of $G$ may then lead to stagnation.

\begin{example}
\label[example]{Ex:pointwise_integral}
Let $g(x,t)=|t|$ and let $x_{L,i}$ and $x_{L,k}$ be two distinct interior vertices of a common simplex in $\mathcal T_L$.
Define $f\in V_h^*$ by
\begin{equation*}
\langle f,v\rangle=v(x_{L,i})\int_\Omega\phi_{L,i}\,dx-v(x_{L,k})\int_\Omega\phi_{L,k}\,dx,\quad v\in V_h.
\end{equation*}
By~\eqref{pointwise_G}, $|\langle f,v\rangle|\leq G_h(v)$ for all $v\in V_h$, so $0$ minimizes $E_h$.
Since $\phi_{j,\ell}\geq0$, we have $G(t\phi_{j,\ell})=G_h(t\phi_{j,\ell})$ for all $t\in\mathbb R$.
Hence all corrections for $E$ vanish when $u^0=0$.
On the other hand, $\phi_{L,i}$ and $\phi_{L,k}$ are positive inside their common simplex, so for $w=\phi_{L,i}-\phi_{L,k}$ we have
\begin{equation*}
G(w)=\int_\Omega|\phi_{L,i}-\phi_{L,k}|\,dx
<\int_\Omega(\phi_{L,i}+\phi_{L,k})\,dx=\langle f,w\rangle.
\end{equation*}
It follows that $E(tw)<E(0)$ for all sufficiently small $t>0$.
Since $0$ does not minimize $E$ on $V_h$, \cref{Thm:SSC} gives $c_G=\infty$ for the restriction of $G$ to $V_h$.
\end{example}

\section{Conclusion}
\label{Sec:Conclusion}
In this paper, we have derived the sharp energy contraction factor of successive subspace correction methods for composite quadratic optimization by extending the Xu--Zikatanov identity.
We have applied the resulting identity and the associated convergence estimates to the block Gauss--Seidel method, the Dykstra algorithm, and multigrid methods for variational inequalities.
Beyond these new results, our analysis suggests several directions for future research.
We conclude by discussing one such direction.

To the best of our knowledge, \cref{Thm:bilateral_sharp,Thm:Tai} give the first matching upper and lower bounds for the worst-case energy contraction factors of the multigrid methods considered here for variational inequalities.
Even for exact local problems, $c_G$ is of order $|\log h|^2$ in two dimensions and $h^{-\frac23}$ in three dimensions.
Thus the sharp energy contraction factor tends to one as the mesh is refined.
This contrasts with recent results on multilevel methods for linear problems, which give condition number bounds independent of the mesh size and polynomial in the spatial dimension~\cite{JPX:2026}.
It is therefore of interest to develop multilevel methods for variational inequalities whose convergence rates are less sensitive to the mesh size, particularly in higher dimensions.

\section*{Disclosure on AI use}
The author used ChatGPT to assist with language editing and the review and refinement of mathematical arguments, particularly with technical aspects of proofs and the construction of counterexamples to assess the sharpness of the results. The author takes full responsibility for the mathematical results, proofs, references, and manuscript content.

\appendix
\section{Proofs of the multilevel estimates}
\label[appendix]{App:multilevel}
We first prove \cref{Lem:monotone}.
The construction of the stable multilevel decomposition modifies the minimum interpolation in~\cite{Tai:2003} and the signed interpolation in~\cite{Tai:2005} to account for the preceding corrections within a sweep.

\begin{proof}[Proof of \cref{Lem:monotone}]
Fix $1\leq j_0\leq L$ and set $v_j^\pm=0$ for $0\leq j<j_0$.
For $j_0\leq j\leq L$, define $v_j^\pm\in V_{h_j}$ by
\begin{equation}
\label{pointwise_minimum}
v_j^\pm(x_{j,k})=
\min_{\substack{j\leq m\leq L,\ 1\leq s\leq N_m,\\ \phi_{j,k}(x)\phi_{m,s}(x)>0}}
\max\{\pm v(x)-\rho_{m,s},0\},\quad 1\leq k\leq N_j,
\end{equation}
where $x$ ranges over fine vertices.
For $j>j_0$, if $\phi_{j-1,i}(x_{j,k})>0$, then $\phi_{j-1,i}>0$ wherever $\phi_{j,k}>0$ by nestedness and nonnegative interpolation.
Thus the minimum defining $v_{j-1}^\pm(x_{j-1,i})$ in~\eqref{pointwise_minimum} is taken over a set containing the one defining $v_j^\pm(x_{j,k})$.
Since the basis functions are nonnegative and sum to at most one, we have $0\leq v_{j-1}^\pm\leq v_j^\pm$.
Moreover, $v_L^\pm(x)=\max\{\pm v(x),0\}$ at every fine vertex $x$ since $\rho_{L,k}=0$.

Define $v_{j,k}\in V_{j,k}$ by
\begin{equation}
\label{monotone_components}
v_{j,k}(x_{j,k})=(v_j^+-v_{j-1}^+)(x_{j,k})-(v_j^--v_{j-1}^-)(x_{j,k}).
\end{equation}
By~\eqref{monotone_components}, $\sum_{j=1}^L\sum_{k=1}^{N_j}v_{j,k}=v_L^+-v_L^-=v$.
For $j<j_0$,~\eqref{pointwise_separation} is immediate.
For $j\geq j_0$, let $x$ be a fine vertex with $\phi_{j,k}(x)>0$.
Taking $(m,s)=(j,k)$ at $x$ in~\eqref{pointwise_minimum}, we obtain
\begin{equation}
\label{monotone_partial_sum}
(v_j^++v_j^-)(x_{j,i})\leq\max\{|v(x)|-\rho_{j,k},0\},\quad \phi_{j,i}(x)>0.
\end{equation}
By monotonicity and~\eqref{monotone_components},
\begin{equation*}
|v_{j,k}(x_{j,k})|\leq(v_j^++v_j^-)(x_{j,k}),\quad
\sum_{m=1}^j\sum_{i=1}^{N_m}|v_{m,i}(x)|\leq(v_j^++v_j^-)(x).
\end{equation*}
Hence~\eqref{monotone_partial_sum} gives~\eqref{pointwise_separation}.
Taking $j=L$ in~\eqref{pointwise_separation} gives equality in the triangle inequality at each interior fine vertex $x$, so every nonzero $v_{j,k}(x)$ has the sign of $v(x)$.

We next prove~\eqref{multilevel_cost}.
By monotonicity, $|v_{j_0}^+(x)-v_{j_0}^-(x)|\leq |v(x)|$ at every fine vertex $x$.
Hence~\eqref{nodal_scaling}, the equivalence of the discrete and continuous $L^2$ norms, and the Poincar\'e inequality give
\begin{equation}
\label{multilevel_first_level}
\sum_{k=1}^{N_{j_0}}\|v_{j_0,k}\|_A^2
\lesssim h_{j_0}^{-2}\|v_{j_0}^+-v_{j_0}^-\|_{L^2(\Omega)}^2
\lesssim h_{j_0}^{-2}\|v\|_A^2.
\end{equation}
For $j>j_0$ and $1\leq k\leq N_j$, let $T\in\mathcal T_{j-1}$ contain $x_{j,k}$ and let $\omega$ be the union of the vertex patches of $T$.
By monotonicity,
\begin{equation*}
0\leq(v_j^\pm-v_{j-1}^\pm)(x_{j,k})\leq\max\{\pm v(x_{j,k}),0\}-v_{j-1}^\pm(x_{j,k}).
\end{equation*}
At each interior vertex $y$ of $T$, choose a minimizing triple $(x,m,s)$ in~\eqref{pointwise_minimum} for $v_{j-1}^\pm(y)$.
Since $t\mapsto\max\{t,0\}$ is $1$-Lipschitz, we have
\begin{equation*}
\max\{\pm v(x_{j,k}),0\}-v_{j-1}^\pm(y)
\leq |v(x_{j,k})-v(x)|+\rho_{m,s}.
\end{equation*}
At a boundary vertex, the same estimate holds with $x=y$ and the last term omitted.

Let $\omega'$ be the union of the elements of $\mathcal T_{j-1}$ meeting $\omega$.
For each minimizing triple, $x\in\omega$ and $\phi_{m,s}(x)>0$, so nestedness gives $x_{m,s}\in\omega$ and hence $\omega_{m,s}\subseteq\omega'$.
Thus every patch entering~\eqref{local_rho} for $\rho_{m,s}$ meets $\omega'$.
Interpolating the vertex estimates at $x_{j,k}$ and using~\eqref{local_rho} and~\eqref{monotone_components}, we obtain
\begin{equation}
\label{patch_bound}
\|v_{j,k}\|_{L^{\infty}(\omega_{j,k})}
\lesssim\|v-v(x_{j,k})\|_{L^{\infty}(\omega)}+
\sum_{m=j-1}^L\left(\sum_{s:\omega_{m,s}\cap\omega'\ne\emptyset}\|w_{m,s}\|_{L^{\infty}(\omega_{m,s})}^2\right)^{\frac{1}{2}}.
\end{equation}

Applying the discrete Sobolev inequality~\cite{XuZou:1998} on each element of $\mathcal T_{j-1}$ in $\omega$ after subtracting the element mean and using the Poincar\'e inequality, we get
\begin{equation}
\label{patch_sobolev}
h_j^{\frac{d}{2}-1}\|v-v(x_{j,k})\|_{L^{\infty}(\omega)}
\lesssim c_d\left(\frac{h_j}{h}\right)\|\nabla v\|_{L^2(\omega)},
\end{equation}
where $c_d$ is defined in~\eqref{c_d}.
Indeed, every element in $\omega$ shares a vertex with $T$, so it suffices to estimate differences of values of $v$ on a single element.
For fixed $j$ and $m\geq j-1$, each $\omega_{m,s}$ meets only a uniformly bounded number of enlarged patches $\omega'$ associated with the vertices $x_{j,k}$, since $h_m\lesssim h_j$ and the meshes are quasi-uniform.
Applying the triangle inequality in $\ell^2$ over $k$ and using~\eqref{nodal_scaling},~\eqref{patch_bound}, and~\eqref{patch_sobolev}, we obtain
\begin{equation}
\label{multilevel_level_bound}
\left(\sum_{k=1}^{N_j}\|v_{j,k}\|_A^2\right)^{\frac{1}{2}}
\lesssim c_d\left(\frac{h_j}{h}\right)\|v\|_A+\sum_{m=j-1}^L
\left(\frac{h_j}{h_m}\right)^{\frac{d}{2}-1}\left(\sum_{s=1}^{N_m}\|w_{m,s}\|_A^2\right)^{\frac{1}{2}}.
\end{equation}
Taking the Euclidean norm over $j>j_0$ in~\eqref{multilevel_level_bound}, we group the terms with $r=m-j$ fixed and apply the triangle inequality.
Together with~\eqref{multilevel_first_level}, this gives
\begin{equation}
\label{multilevel_sum_bound}
\resizebox{\linewidth}{!}{$\displaystyle
\sum_{j=1}^L\sum_{k=1}^{N_j} \|v_{j,k}\|_A^2
\lesssim\left(h_{j_0}^{-2}+\sum_{j=j_0+1}^L c_d\left(\frac{h_j}{h}\right)^2\right)\|v\|_A^2
+\left(\sum_{r=-1}^{L-j_0-1}2^{r\left(\frac{d}{2}-1\right)}\right)^2\sum_{j=1}^L\sum_{k=1}^{N_j} \|w_{j,k}\|_A^2.$}
\end{equation}
For $d=2$ take $j_0=1$.
For $d=3$ take $h_{j_0}\simeq h^{\frac{1}{3}}$ to balance $h_{j_0}^{-2}$ and $\frac{h_{j_0}}{h}$.
This proves~\eqref{multilevel_cost} since both coefficients in~\eqref{multilevel_sum_bound} are $O(C_{d,h})$ in either case.
\end{proof}

We next prove \cref{Lem:restricted}, which is used for the lower bound in \cref{Thm:bilateral_sharp}.

\begin{proof}[Proof of \cref{Lem:restricted}]
Given $\mathcal A$ and $\eta\in V_{h,\mathcal A}^*$, let $w\in V_{h,\mathcal A}$ satisfy
\begin{equation}
\label{active_riesz}
\langle Aw,z\rangle=\langle\eta,z\rangle,\quad z\in V_{h,\mathcal A}.
\end{equation}
We choose $\mathcal A$ and $\eta$ so that $\|w\|_A\gtrsim C_{d,h}$ and the left-hand side of~\eqref{active_lower_test} is $O(C_{d,h})$.

Let $m=\lfloor L/2 \rfloor$ and choose $j_0$ so that $N_{j_0}\simeq\sum_{j=m}^L h_j^{2-d}$.
Since $N_j\simeq h_j^{-d}$ for large $j$, this amounts to taking $h_{j_0}\simeq L^{-\frac{1}{2}}$ for $d=2$ and $h_{j_0}\simeq h^{\frac{1}{3}}$ for $d=3$.
In either case, $m-j_0\simeq L$ and
\begin{equation}
\label{active_sum}
N_{j_0}\sum_{j=j_0+1}^L h_j^{d-2}\simeq C_{d,h}.
\end{equation}
Let $\mathcal A$ consist of all interior vertices of $\mathcal T_{j_0}$.
By nestedness, only levels $j>j_0$ contribute to the sum in~\eqref{active_lower_test}.

Choose a nonnegative finite element function $v_0$ on a fixed level such that $v_0\geq1$ on a ball contained in $\Omega$.
For $m\leq j\leq L$, let $v_j\in V_{h_j}$ vanish on $\mathcal A$ and agree with $v_0$ at all other vertices of $\mathcal T_j$.
To control the energy of the modification, we average the $v_j$ with weights $h_j^{2-d}$, which are comparable to $\|\phi_{j,k}\|_A^{-2}$ by~\eqref{nodal_scaling}.
Set
\begin{equation}
\label{active_test_pair}
v=\frac{\sum_{j=m}^L h_j^{2-d}v_j}{\sum_{j=m}^L h_j^{2-d}},
\quad
\langle\eta,z\rangle=\int_\Omega\frac{z(x)}{\operatorname{dist}(x,\mathcal A)^2}\,dx,
\quad z\in V_{h,\mathcal A}.
\end{equation}
Then $v\in V_{h,\mathcal A}$ and $v\geq0$.
The integral in~\eqref{active_test_pair} is finite since $z$ is piecewise linear and vanishes on $\mathcal A$.

Each $v_0-v_j$ is a sum of $N_{j_0}$ nodal basis functions with uniformly bounded coefficients.
Applying~\eqref{path_sum_norm} to $v_0-v$ and using~\eqref{nodal_scaling}, we obtain
\begin{equation}
\label{active_energy}
\|v_0-v\|_A^2\lesssim
\frac{N_{j_0}\sum_{j=m}^L h_j^{2(2-d)}h_j^{d-2}}
     {(\sum_{j=m}^L h_j^{2-d})^2}
=\frac{N_{j_0}}{\sum_{j=m}^L h_j^{2-d}}\simeq1.
\end{equation}
Since $v_0$ is fixed, it follows that $\|v\|_A\lesssim1$.

By quasi-uniformity, the concentric ball of half the radius contains $\gtrsim N_{j_0}$ vertices $a\in\mathcal A$.
For sufficiently small $c>0$ and large $C>0$, the annuli $Ch_m<|x-a|<ch_{j_0}$ about these vertices are disjoint and $\operatorname{dist}(x,\mathcal A)=|x-a|$ there.
On these annuli, $v=v_0\geq1$ since $v_0-v$ is supported within distance $h_m$ of $\mathcal A$.
The radial integral below is comparable to $\log(h_{j_0}/h_m)\simeq L$ for $d=2$ and to $h_{j_0}$ for $d=3$.
Hence, by~\eqref{active_sum},
\begin{equation}
\label{active_pairing}
\langle\eta,v\rangle\gtrsim N_{j_0}\int_{Ch_m}^{ch_{j_0}}r^{d-3}\,dr
\simeq N_{j_0}\sum_{j=j_0+1}^L h_j^{d-2}\simeq C_{d,h}.
\end{equation}

By~\eqref{active_riesz},~\eqref{active_energy}, and~\eqref{active_pairing}, we have $C_{d,h}\lesssim\langle\eta,v\rangle=\langle Aw,v\rangle\leq\|w\|_A\|v\|_A\lesssim\|w\|_A$.

For $j>j_0$ and $\phi_{j,k}\in V_{h,\mathcal A}$, we have
\begin{equation}
\label{active_hat}
\langle\eta,\phi_{j,k}\rangle\lesssim h_j^{d-2}
\left(1+\frac{\operatorname{dist}(x_{j,k},\mathcal A)}{h_j}\right)^{-2}.
\end{equation}
Indeed, if $\operatorname{dist}(x_{j,k},\mathcal A)>2h_j$,~\eqref{active_hat} follows from $|\omega_{j,k}|\lesssim h_j^d$.
Otherwise, by quasi-uniformity, only a bounded number of vertices $a\in\mathcal A$ can be nearest to points of $\omega_{j,k}$.
On the part nearest to $a$, we have $|x-a|\leq3h_j$.
Since $\phi_{j,k}(a)=0$ and $\|\nabla\phi_{j,k}\|_{L^\infty(\Omega)}\lesssim h_j^{-1}$ by shape regularity and quasi-uniformity, we have $\phi_{j,k}(x)\lesssim |x-a|/h_j$.
Thus $\langle\eta,\phi_{j,k}\rangle\lesssim h_j^{-1}\int_0^{3h_j}r^{d-2}\,dr\simeq h_j^{d-2}$.

For each integer $q\geq0$, at most $O(N_{j_0}2^{qd})$ vertices $x_{j,k}$ satisfy
$2^qh_j\leq h_j+\operatorname{dist}(x_{j,k},\mathcal A)<2^{q+1}h_j$.
Thus~\eqref{nodal_scaling} and~\eqref{active_hat} yield
\begin{equation}
\label{active_level_bound}
\sum_{\substack{1\leq k\leq N_j,\\\phi_{j,k}\in V_{h,\mathcal A}}}
\frac{\langle\eta,\phi_{j,k}\rangle^2}{\|\phi_{j,k}\|_A^2}
\lesssim N_{j_0}h_j^{d-2}\sum_{q=0}^{\infty}2^{(d-4)q}
\lesssim N_{j_0}h_j^{d-2}.
\end{equation}
Summing~\eqref{active_level_bound} over $j>j_0$ and using~\eqref{active_riesz} and~\eqref{active_sum}, we bound the left-hand side of~\eqref{active_lower_test} by a constant multiple of $C_{d,h}$.
Since $\|w\|_A\gtrsim C_{d,h}$, this proves~\eqref{active_lower_test}.
\end{proof}

\bibliographystyle{siamplain}
\bibliography{references}

\begin{thebibliography}{10}

\bibitem{Badea:2006}
{\sc L.~Badea}, {\em Convergence rate of a {Schwarz} multilevel method for the
  constrained minimization of nonquadratic functionals}, SIAM J. Numer. Anal.,
  44 (2006), pp.~449--477.

\bibitem{Badea:2014}
{\sc L.~Badea}, {\em Global convergence rate of a standard multigrid method for
  variational inequalities}, IMA J. Numer. Anal., 34 (2014), pp.~197--216.

\bibitem{BK:2012}
{\sc L.~Badea and R.~Krause}, {\em One- and two-level {Schwarz} methods for
  variational inequalities of the second kind and their application to
  frictional contact}, Numer. Math., 120 (2012), pp.~573--599.

\bibitem{BTW:2003}
{\sc L.~Badea, X.-C. Tai, and J.~Wang}, {\em Convergence rate analysis of a
  multiplicative {Schwarz} method for variational inequalities}, SIAM J. Numer.
  Anal., 41 (2003), pp.~1052--1073.

\bibitem{BC:2011}
{\sc H.~H. Bauschke and P.~L. Combettes}, {\em Convex Analysis and Monotone
  Operator Theory in {Hilbert} Spaces}, Springer, New York, 2011.

\bibitem{Beck:2015}
{\sc A.~Beck}, {\em On the convergence of alternating minimization for convex
  programming with applications to iteratively reweighted least squares and
  decomposition schemes}, SIAM J. Optim., 25 (2015), pp.~185--209.

\bibitem{BT:2013}
{\sc A.~Beck and L.~Tetruashvili}, {\em On the convergence of block coordinate
  descent type methods}, SIAM J. Optim., 23 (2013), pp.~2037--2060.

\bibitem{BPWX:1991}
{\sc J.~H. Bramble, J.~E. Pasciak, J.~P. Wang, and J.~Xu}, {\em Convergence
  estimates for product iterative methods with applications to domain
  decomposition}, Math. Comp., 57 (1991), pp.~1--21.

\bibitem{Brenner:2013}
{\sc S.~C. Brenner}, {\em An additive analysis of multiplicative {Schwarz}
  methods}, Numer. Math., 123 (2013), pp.~1--19.

\bibitem{BR:1965}
{\sc A.~Br{\o}ndsted and R.~T. Rockafellar}, {\em On the subdifferentiability
  of convex functions}, Proc. Amer. Math. Soc., 16 (1965), pp.~605--611.

\bibitem{BF:2024}
{\sc E.~Bueler and P.~E. Farrell}, {\em A full approximation scheme multilevel
  method for nonlinear variational inequalities}, SIAM J. Sci. Comput., 46
  (2024), pp.~A2421--A2444.

\bibitem{Carstensen:1997}
{\sc C.~Carstensen}, {\em Domain decomposition for a non-smooth convex
  minimization problem and its application to plasticity}, Numer. Linear
  Algebra Appl., 4 (1997), pp.~177--190.

\bibitem{CP:2015}
{\sc A.~Chambolle and T.~Pock}, {\em A remark on accelerated block coordinate
  descent for computing the proximity operators of a sum of convex functions},
  SMAI J. Comput. Math., 1 (2015), pp.~29--54.

\bibitem{CTWY:2015}
{\sc H.~Chang, X.-C. Tai, L.-L. Wang, and D.~Yang}, {\em Convergence rate of
  overlapping domain decomposition methods for the {Rudin--Osher--Fatemi} model
  based on a dual formulation}, SIAM J. Imaging Sci., 8 (2015), pp.~564--591.

\bibitem{Chen:2011}
{\sc L.~Chen}, {\em Deriving the {X-Z} identity from auxiliary space method},
  in Domain Decomposition Methods in Science and Engineering {XIX}, vol.~78 of
  Lect. Notes Comput. Sci. Eng., Berlin, Heidelberg, 2011, Springer,
  pp.~309--316.

\bibitem{CHW:2020}
{\sc L.~Chen, X.~Hu, and S.~M. Wise}, {\em Convergence analysis of the fast
  subspace descent method for convex optimization problems}, Math. Comp., 89
  (2020), pp.~2249--2282.

\bibitem{Dykstra:1983}
{\sc R.~L. Dykstra}, {\em An algorithm for restricted least squares
  regression}, J. Amer. Statist. Assoc., 78 (1983), pp.~837--842.

\bibitem{GM:1989}
{\sc N.~Gaffke and R.~Mathar}, {\em A cyclic projection algorithm via duality},
  Metrika, 36 (1989), pp.~29--54.

\bibitem{GK:2009}
{\sc C.~Gr{\"a}ser and R.~Kornhuber}, {\em Multigrid methods for obstacle
  problems}, J. Comput. Math., 27 (2009), pp.~1--44.

\bibitem{Han:1988}
{\sc S.-P. Han}, {\em A successive projection method}, Math. Program., 40
  (1988), pp.~1--14.

\bibitem{HL:2025}
{\sc S.~Hilb and A.~Langer}, {\em A general decomposition method for a convex
  problem related to total variation minimization}, SMAI J. Comput. Math., 11
  (2025), pp.~693--726.

\bibitem{Hoffman:1952}
{\sc A.~J. Hoffman}, {\em On approximate solutions of systems of linear
  inequalities}, J. Res. Nat. Bur. Standards, 49 (1952), pp.~263--265.

\bibitem{JPX:2025}
{\sc B.~Jiang, J.~Park, and J.~Xu}, {\em Subspace correction as a general
  framework for convex optimization algorithms}, arXiv preprint
  arXiv:2505.09765,  (2025).

\bibitem{JPX:2026}
{\sc B.~Jiang, J.~Park, and J.~Xu}, {\em A polynomial dimension-dependence
  analysis of {Bramble--Pasciak--Xu} preconditioners}, Math. Comp.,  (2026).

\bibitem{Kornhuber:1994}
{\sc R.~Kornhuber}, {\em Monotone multigrid methods for elliptic variational
  inequalities. {I}}, Numer. Math., 69 (1994), pp.~167--184.

\bibitem{Kornhuber:1996}
{\sc R.~Kornhuber}, {\em Monotone multigrid methods for elliptic variational
  inequalities. {II}}, Numer. Math., 72 (1996), pp.~481--499.

\bibitem{LN:2017}
{\sc C.-O. Lee and C.~Nam}, {\em Primal domain decomposition methods for the
  total variation minimization, based on dual decomposition}, SIAM J. Sci.
  Comput., 39 (2017), pp.~B403--B423.

\bibitem{LP:2025}
{\sc Y.-J. Lee and J.~Park}, {\em Parallel subspace correction methods for
  semicoercive and nearly semicoercive convex optimization with applications to
  nonlinear {PDEs}}, Math. Comp.,  (2025).

\bibitem{LWXZ:2008}
{\sc Y.-J. Lee, J.~Wu, J.~Xu, and L.~Zikatanov}, {\em A sharp convergence
  estimate for the method of subspace corrections for singular systems of
  equations}, Math. Comp., 77 (2008), pp.~831--850.

\bibitem{LST:2019}
{\sc X.~Li, D.~Sun, and K.-C. Toh}, {\em A block symmetric {Gauss--Seidel}
  decomposition theorem for convex composite quadratic programming and its
  applications}, Math. Program., 175 (2019), pp.~395--418.

\bibitem{Mandel:1984}
{\sc J.~Mandel}, {\em A multilevel iterative method for symmetric, positive
  definite linear complementarity problems}, Appl. Math. Optim., 11 (1984),
  pp.~77--95.

\bibitem{Nesterov:2013}
{\sc Y.~Nesterov}, {\em Gradient methods for minimizing composite functions},
  Math. Program., 140 (2013), pp.~125--161.

\bibitem{Pang:2016}
{\sc C.~H.~J. Pang}, {\em The supporting halfspace--quadratic programming
  strategy for the dual of the best approximation problem}, SIAM J. Optim., 26
  (2016), pp.~2591--2619.

\bibitem{Park:2020}
{\sc J.~Park}, {\em Additive {Schwarz} methods for convex optimization as
  gradient methods}, SIAM J. Numer. Anal., 58 (2020), pp.~1495--1530.

\bibitem{Park:2024VI}
{\sc J.~Park}, {\em Additive {Schwarz} methods for fourth-order variational
  inequalities}, J. Sci. Comput., 101 (2024).
\newblock Paper No. 74.

\bibitem{Park:2024}
{\sc J.~Park}, {\em Additive {Schwarz} methods for semilinear elliptic problems
  with convex energy functionals: {Convergence} rate independent of
  nonlinearity}, SIAM J. Sci. Comput., 46 (2024), pp.~A1373--A1396.

\bibitem{PX:2025}
{\sc J.~Park and J.~Xu}, {\em Auxiliary space theory for the analysis of
  iterative methods for semidefinite linear systems}, arXiv preprint
  arXiv:2509.07179,  (2025).

\bibitem{Rockafellar:1967}
{\sc R.~Rockafellar}, {\em Duality and stability in extremum problems involving
  convex functions}, Pacific J. Math., 21 (1967), pp.~167--187.

\bibitem{Tai:2003}
{\sc X.-C. Tai}, {\em Rate of convergence for some constraint decomposition
  methods for nonlinear variational inequalities}, Numer. Math., 93 (2003),
  pp.~755--786.

\bibitem{Tai:2005}
{\sc X.-C. Tai}, {\em Nonlinear positive interpolation operators for analysis
  with multilevel grids}, in Domain Decomposition Methods in Science and
  Engineering, vol.~40 of Lect. Notes Comput. Sci. Eng., Berlin, 2005,
  Springer, pp.~477--484.

\bibitem{TE:1998}
{\sc X.-C. Tai and M.~Espedal}, {\em Rate of convergence of some space
  decomposition methods for linear and nonlinear problems}, SIAM J. Numer.
  Anal., 35 (1998), pp.~1558--1570.

\bibitem{TX:2002}
{\sc X.-C. Tai and J.~Xu}, {\em Global and uniform convergence of subspace
  correction methods for some convex optimization problems}, Math. Comp., 71
  (2002), pp.~105--124.

\bibitem{Tibshirani:2017}
{\sc R.~J. Tibshirani}, {\em Dykstra's algorithm, {ADMM}, and coordinate
  descent: {Connections}, insights, and extensions}, in Advances in Neural
  Information Processing Systems, vol.~30, Curran Associates, Inc., 2017,
  pp.~517--528.

\bibitem{TW:2005}
{\sc A.~Toselli and O.~Widlund}, {\em Domain Decomposition Methods---Algorithms
  and Theory}, Springer, Berlin, 2005.

\bibitem{TSFO:2015}
{\sc G.~Tran, H.~Schaeffer, W.~M. Feldman, and S.~J. Osher}, {\em An {$L^1$}
  penalty method for general obstacle problems}, SIAM J. Appl. Math., 75
  (2015), pp.~1424--1444.

\bibitem{Tseng:2001}
{\sc P.~Tseng}, {\em Convergence of a block coordinate descent method for
  nondifferentiable minimization}, J. Optim. Theory Appl., 109 (2001),
  pp.~475--494.

\bibitem{vonNeumann:1950}
{\sc J.~von Neumann}, {\em Functional Operators. {II}. The Geometry of
  Orthogonal Spaces}, Princeton University Press, Princeton, NJ, 1950.

\bibitem{WP:2024}
{\sc X.~Wang and T.~K. Pong}, {\em Convergence rate analysis of a
  {Dykstra}-type projection algorithm}, SIAM J. Optim., 34 (2024),
  pp.~563--589.

\bibitem{WK:2003}
{\sc B.~I. Wohlmuth and R.~H. Krause}, {\em Monotone multigrid methods on
  nonmatching grids for nonlinear multibody contact problems}, SIAM J. Sci.
  Comput., 25 (2003), pp.~324--347.

\bibitem{WLXZ:2008}
{\sc J.~Wu, Y.-J. Lee, J.~Xu, and L.~Zikatanov}, {\em Convergence analysis on
  iterative methods for semidefinite systems}, J. Comput. Math., 26 (2008),
  pp.~797--815.

\bibitem{Xu:1992}
{\sc J.~Xu}, {\em Iterative methods by space decomposition and subspace
  correction}, SIAM Rev., 34 (1992), pp.~581--613.

\bibitem{XZ:2002}
{\sc J.~Xu and L.~Zikatanov}, {\em The method of alternating projections and
  the method of subspace corrections in {Hilbert} space}, J. Amer. Math. Soc.,
  15 (2002), pp.~573--597.

\bibitem{XZ:2017}
{\sc J.~Xu and L.~Zikatanov}, {\em Algebraic multigrid methods}, Acta Numer.,
  26 (2017), pp.~591--721.

\bibitem{XuZou:1998}
{\sc J.~Xu and J.~Zou}, {\em Some nonoverlapping domain decomposition methods},
  SIAM Rev., 40 (1998), pp.~857--914.

\end{thebibliography}
\end{document}